\documentclass[a4paper,12pt]{article}
\providecommand{\MR}{\relax\ifhmode\unskip\space\fi MR }

\usepackage{enumitem}
\usepackage{setspace}
\usepackage{latexsym} 
\usepackage[utf8]{inputenc}
\usepackage[english]{babel}
\usepackage{amsfonts,amsmath,amssymb,amsbsy,amsthm}
\usepackage[mathscr]{euscript}
\usepackage{pstricks}
\usepackage{multirow}
\usepackage{verbatim}
\usepackage{color}
\usepackage{graphicx}
\usepackage{float}
\usepackage{enumitem}
\usepackage{thmtools}
\usepackage{thm-restate}

\usepackage[sc]{mathpazo}

\theoremstyle{plain}
\newtheorem{theorem}{Theorem}
\newtheorem*{theorem-nn}{Theorem}
\newtheorem{conjecture}[theorem]{Conjecture}
\newtheorem{corollary}{Corollary}[theorem]

\newtheorem{lemma}{Lemma}
\newtheorem{claim}{Claim}[lemma]

\newtheorem{problem}[theorem]{Problem}

\newcommand{\calS}{{\mathcal{S}}}

\newcommand{\ar}{{\textrm{sr}}}
\newcommand{\e}{{\textrm{e}}}

\newcommand{\totalcomp}{{\textrm{c}}}
\newcommand{\totaldelta}{{\Delta}}

\newcommand{\totaltrapped}{{\textrm{tt}}}
\newcommand{\TT}{{\rm{TE}}}
\newcommand{\ov}{{\rm{ov}}} 
\newcommand{\ev}{{\rm{ev}}} 
\newcommand{\pn}{{\rm{pn}}} 

\usepackage{tikz}
\usepackage{subcaption}
\usetikzlibrary{shapes.geometric, decorations.pathmorphing}

\tikzset{
ellipseRed/.style={red, thick, dashed, line width=2pt},
ellipseBlue/.style={blue, thick, dotted, line width=2pt},
edgeRed/.style={red, thick, dashed, line width=2pt},
edgeBlue/.style={blue, thick, dotted, line width=2pt},
edgeBlack/.style={black, thick, line width=2pt},
vertexBlueCircleRed/.style={
draw=red, dashed, thick, circle, inner sep=2pt, 
text=blue, font=\Large, line width=2pt
},
vertexRedCircleBlue/.style={
draw=blue, dotted, thick, circle, inner sep=2pt, 
text=red, font=\Large, line width=2pt
},
vertexBlueCircleBlue/.style={
draw=blue, dotted, thick, circle, inner sep=2pt, 
text=blue, font=\Large, line width=2pt
},
vertexRedCircleRed/.style={
draw=red, dashed, thick, circle, inner sep=2pt, 
text=red, font=\Large, line width=2pt
}
}

\colorlet{setfilling}{green!5!white}
\colorlet{setborder}{gray}

\usepackage{xcolor}

\author{Fábio Botler \hspace{1cm} Luiz Hoffmann \hspace{1cm} Cecilia Mileski de Paula \\ Vinicius Fernandes dos Santos \hspace{1cm} João Pedro de Souza}

\title{Decompositions of triangle-free graphs \\with a perfect matching\\
into few trees with sublinear maximum degree}

\begin{document}
	\maketitle

\begin{abstract}
		Gallai Conjecture asserts that the edge set of every connected \(n\)-vertex graph 
        can be partitioned into at most \(\lceil n/2\rceil\) paths.
        In 1978, Chung proved that the edge set of every connected \(n\)-vertex graph 
        can be partitioned into at most \(\lceil n/2\rceil\) trees,
        and in 2019 Botler proved that the edge set of every connected \(n\)-vertex graph 
        can be partitioned into at most \(\lceil n/2\rceil\) trees with maximum degree at most \(\lceil n/2\rceil\).
        Recently, Botler and Hoffmann improved this last result 
        by proving that 
        the edge set of every connected \(n\)-vertex graph 
        can be partitioned into at most \(\lceil n/2\rceil\) trees with maximum degree at most \(\lceil n/4\rceil + 2\).
		In this paper, we prove that the edge set of every \(n\)-vertex triangle-free graph that contains a perfect matching
        can be partitioned into at most \(n/2\) trees with maximum degree at most \(\sqrt{18n} + 4\).
        
		\smallskip
		\noindent\textbf{keywords:} Decomposition, Path, tree, maximum degree, triangle-free.
\end{abstract}

\section{Introduction}

In this paper, every graph is finite and simple, i.e., has no loops or multiple edges.
A \emph{decomposition} of a graph \(G\) is a set \(\mathcal{D}\) of subgraphs of \(G\)
whose edge sets partition \(E(G)\).
In other words, the elements of \(\mathcal{D}\) are edge-disjoint subgraphs of \(G\)
that together contain each edge of \(G\).
A \emph{path decomposition} of a graph \(G\) is a decomposition of \(G\) 
whose elements are paths of \(G\).
As reported by Lovász~\cite{lovasz1968covering},
Erd\H{o}s asked what is the minimum cardinality of a path decomposition of a graph,
and, to answer such a question, Gallai conjectured 
that every connected graph on \(n\) vertices
admits a path decomposition of cardinality at most \(\lceil n/2\rceil\).
\begin{conjecture}[Gallai Conjecture]\label{conj:gallai}
  Every connected graph on \(n\) vertices can be decomposed into at most \(\lceil n/2\rceil\) paths.
\end{conjecture}
Conjecture~\ref{conj:gallai} is also known as \emph{Gallai's Path Decomposition Conjecture},
and, so far, is an open problem.
Conjecture~\ref{conj:gallai} first appeared in a paper of Lovász~\cite{lovasz1968covering},
which approached Conjecture~\ref{conj:gallai} by allowing the use of cycles,
and presented the following result.
\begin{theorem}[Lovász, 1968]\label{thm:lovasz}
  Every (not necessarily connected) graph $G$ on \(n\) vertices can be decomposed into at most \(\lfloor n/2\rfloor\) paths and cycles.
\end{theorem}
Note that, since a cycle uses precisely two edges of each of its vertices,
if \(\mathcal{D}\) is a decomposition of a graph \(G\) into paths and cycles,
then \(\mathcal{D}\) contains at least \(\ov(G)/2\) paths,
where \(\ov(G)\) denotes the number of vertices of \(G\) with odd degree.
In particular, Lovász's result verifies Conjecture~\ref{conj:gallai} for graphs that contain at most one vertex with even degree.
Another consequence of Theorem~\ref{thm:lovasz} is as follows.
Suppose that \(G\) is a graph with \(n\) non-isolated vertices,
and contains a non-isolated vertex with even degree,
and let \(G'\) be a graph obtained from a graph \(G\) by adding, for each 
non-isolated vertex \(u\) (but one) of even degree in \(G\), a new vertex adjacent to \(u\).
Then \(G'\) is a graph on \(n + \ev(G) - 1\) vertices and contains at most one vertex with even degree, 
where \(\ev(G)\) denotes the number of non-isolated vertices of \(G\) with even degree.
Then, by Theorem~\ref{thm:lovasz}, 
\(G'\) admits a path decomposition \(\mathcal{D}'\) with at most \(\lfloor (n + \ev(G) - 1)/2\rfloor\) paths.
Now, since each path \(P'\in\mathcal{D'}\) consists of a path of \(G\) by, possibly, 
adding a pendent edge at either of its end vertices, 
\(\mathcal{D'}\) induces a path decomposition of \(G\)
of cardinality at most \(\lfloor(n+\ev(G)-1)/2\rfloor\).
Since \(\ev(G) \leq n\), this implies that every graph with \(n\) vertices
can be decomposed into at most \(n - 1\) paths.
With these results Lovász initiated three lines of approach to Conjecture~\ref{conj:gallai}
each of which consists of relaxing one of its conditions:
(i) the totality of graphs for which Conjecture~\ref{conj:gallai} holds; 
(ii) the bound on the number of paths in a minimum path decomposition; and
(iii) the structure of the elements of the decomposition.
We briefly discuss these directions in order to motivate this paper.

\smallskip\noindent
\textbf{(i) Relaxing the totality of graphs that satisfy Conjecture~\ref{conj:gallai}.}
Let \(G\) be a connected graph with \(n\) vertices, and let \(H\) be the subgraph of \(G\)
induced by its vertices of even degree.
Alternatively, \(H\) is the graph obtained from \(G\) by removing its vertices of odd degree (all at once).
The graph \(H\) is called the \emph{E-subgraph} of \(G\).
In what follows, the \emph{path number} of \(G\), denoted by \(\pn(G)\), is the cardinality of a minimum path decomposition of \(G\).
Lovász's result then says that if \(H\) is either empty or a single vertex,
then \(\pn(G) \leq\lfloor n/2\rfloor\).
Following Lovász's paper, and using the same technique, Pyber~\cite{pyber1996covering} proved
that if \(H\) is a forest, 
then \(\pn(G) \leq\lfloor n/2\rfloor\).
By improving Lovász's technique, Fan~\cite{fan2005path} extended Pyber's result
by proving that if each block of \(H\) is triangle-free and has maximum degree at most \(3\),
then \(\pn(G) \leq\lfloor n/2\rfloor\).
A further result in this direction was obtained by Botler and Sambinelli~\cite{botler2021towards},
who proved that if \(H\) has maximum degree at most \(3\),
then \(\pn(G) \leq\lceil n/2\rceil\). 
Botler and Sambinelli~\cite{botler2021towards} also extend Fan's result~\cite{fan2005path}
by allowing each component of the E-subgraph to contain triangles in at most one block,
i.e., they proved that if each block of \(H\) has maximum degree at most 3, 
and at most one block of each component of \(H\) has triangles,
then \(\pn(G) \leq \lceil n/2\rceil\).

Conjecture~\ref{conj:gallai} has also been verified for several classes of graphs.
Favaron and Kouider~\cite{favaron1985path} verified Conjecture~\ref{conj:gallai} for Eulerian graphs with maximum degree \(4\),
and Bonamy and Perrett~\cite{bonamy2019gallai} verified it for graphs with maximum degree \(5\)
by showing that a minimum counterexample satisfies Pyber's condition above.
Chu, Fan, and Liu~\cite{chu2021gallai} extended Bonamy and Perrett's result by verifying Conjecture~\ref{conj:gallai}
for graphs with maximum degree \(6\) under the condition that vertices with degree \(6\) induce an independent set.
Exploring a different parameter, 
Kindermann, Schlipf, and Schulz~\cite{kindermann2017gallai}
verified Conjecture~\ref{conj:gallai} for series-parallel graphs,
and Botler, Sambinelli, Coelho, and Lee~\cite{botler2020gallai} verified it for graphs with treewidth at most \(3\).
Lu and Yi~\cite{LuYi24} verified it for graphs with treewidth at most \(4\),
and Zhang, Liu, and Hong~\cite{ZhangLiuHong24}
verified it for \(3\)-degenerate graphs.
Botler and Jiménez~\cite{botler2019decompositionsregular}
verified Conjecture~\ref{conj:gallai} for \(2k\)-regular graphs
with girth at least \(2k-2\) that contain two disjoint perfect matchings, for \(k\geq 3\).
In 2019, Botler, Jiménez, and Sambinelli~\cite{botler2019gallai}
verified Conjecture~\ref{conj:gallai} for triangle-free planar graphs,
and, in 2021, Blanché, Bonamy, and Bonichon~\cite{blanche2021gallai}
extended this result for all connected planar graphs. 
More recently, Zhang, Liu, and Hong~\cite{ZhangLiuHong26} announced a proof of Conjecture~\ref{conj:gallai} for graphs with no minor of \(K_5\).

\smallskip\noindent
\textbf{(ii) Relaxing the bound on the number of paths in a minimum path decomposition.}
The first improvement on Lovász's upper bound on the path number 
was given by Donald~\cite{Donald1980upper}, who proved that \(\pn(G) \leq \lfloor 3n/4\rfloor\),
and also corrected a technical issue in Lovász's argument~\cite{lovasz1968covering}.
A second step was taken 
by Dean and Kouider~\cite{dean2000gallai} and, independently,
by Yan~\cite{yan1998path},
who improved Donald's result showing that \(\pn(G) \leq \lfloor 2n/3\rfloor\) for every graph on \(n\) vertices,
even if it is disconnected,
which is tight due to a disjoint union of triangles. 
Harding and McGuinness~\cite{harding2014gallai}
extended these results proving that
if \(G\) has girth \(g\geq 4\),
then \(\pn(G) \leq \frac{\ov(G)}{2} + \left\lfloor\left(\frac{1}{2} + \frac{1}{2g}\right)\ev(G)\right\rfloor\). 
In the particular case \(g = 4\),
Harding and McGuinness' result implies that 
if \(G\) is a triangle-free graph with \(n\) vertices, 
then \(\pn(G) \leq \lfloor 5n/8\rfloor\).
Chu, Fan and Zhou~\cite{chu2022path} improved the latter result
by showing that if \(G\) is a triangle-free graph with \(n\) vertices, 
then \(\pn(G) \leq \lfloor 3n/5\rfloor\). 
Another result in this direction is
due to Kindermann, Schlipf, and Schulz~\cite{kindermann2017gallai}, who proved that for every planar \(3\)-tree \(G\) with \(n\) vertices we have \(\pn(G) \leq \lfloor 5n/8\rfloor\). 
Finally, Gir{\~a}o, Granet, K{\"u}hn, and Osthus~\cite{GiraoGranetKuhnOsthus21} proved that 
if \(G\) is a sufficiently large graph on \(n\) vertices and has linear minimum degree, then  \(\pn(G) \leq n/2 + o(n)\).

\smallskip\noindent
\textbf{(iii) Relaxing the structure of the elements of the decomposition.}
As observed above, Theorem~\ref{thm:lovasz} approaches Conjecture~\ref{conj:gallai} by allowing the use of cycles together with paths,
i.e., by requiring only that the decomposition elements have maximum degree at most \(2\), and not be necessarily acyclic.
This allows Lovász to attain the bound \(\lfloor n/2\rfloor\), which is tight, for example, 
for complete graphs with an odd number of vertices,
in which case Theorem~\ref{thm:lovasz} yields a Hamilton cycle decomposition.
In another direction, by weakening the maximum degree condition, while keeping the acyclicity condition,
Chung~\cite{CHUNG197823} proved that every connected graph 
on \(n\) vertices can be decomposed into at most \(\lceil n/2\rceil\) trees.
Chung's result is tight.
Indeed, each tree contains at most \(n-1\) edges,
and hence a clique with an odd number of vertices (or, more generally, any graph with more than \(\lfloor n/2\rfloor (n-1)\) edges) 
cannot be decomposed into at most \(\lfloor n/2\rfloor\) trees.
In this paper, we aim to strengthen Chung's result 
by considering the following problem.
\begin{problem}\label{problem:main}
Given a positive integer \(n\),
  what is the minimum positive integer \(D(n)\) for which 
  every connected graph with \(n\) vertices 
  can be decomposed into at most \(\lceil n/2\rceil\) trees
  each with maximum degree at most \(D(n)\)?
\end{problem}
Naturally, proving that \(D(n)\leq 2\) in Problem~\ref{problem:main} yields Conjecture~\ref{conj:gallai}.
In 2019, Botler~\cite{botler2019decomposition} proved that
every connected graph with \(n\) vertices
can be decomposed into at most \(\lceil n/2\rceil\) trees
with maximum degree at most \(\lceil n/2\rceil\),
i.e., that \(D(n) \leq \lceil n/2\rceil\);
and in 2025, with the aid of a computer,
Botler and Hoffmann~\cite{botler2025decompositions} improved the maximum degree condition above to \(D(n) \leq \lceil n/4\rceil + 2\).
In this paper, we prove that 
every triangle-free graph on \(n\) vertices that contains a perfect matching can be decomposed into at most \(n/2\) trees
each with sublinear maximum degree.
More specifically, we prove that every such tree has maximum degree \(O(\sqrt{n})\).

\begin{restatable}{theorem}{maintheorem}
\label{thm:main}
  Let \(G\) be a triangle-free graph on \(n\) vertices and that contains a perfect matching.
  Then \(G\) can be decomposed into at most \(n/2\)
    trees with maximum degree at most \(\sqrt{18n}+4\).
\end{restatable}

Observe that, since we condition \(G\) to contain a perfect matching, \(n\) is even in Theorem~\ref{thm:main},
and hence the ceiling can be omitted.
An easy corollary of Theorem~\ref{thm:main} is obtained as follows.
Given a graph \(G\), denote by \(\alpha'(G)\) the cardinality of a maximum matching of \(G\).
Let \(G\) be a triangle-free graph on \(n\) vertices, 
let \(M\) be a maximum matching of \(G\),
and suppose that \(|M| = \alpha'(G) < n/2\).
Let \(U_M\) be the set of vertices of \(G\) that are not incident to edges of \(M\),
and let \(G'\) be the graph obtained from \(G\) by adding, for each vertex \(u\) in \(U_M\), 
a new vertex adjacent to \(u\).
Note that \(|U_M| = n - 2\alpha'(G)\).
Then \(G'\) is a graph with \(n + |U_M| = 2n - 2\alpha'(G)\) vertices and has a perfect matching.
Then, by Theorem~\ref{thm:main}, \(G'\) can be decomposed into at most \((2n - 2\alpha'(G))/2 = n - \alpha'(G)\) trees with maximum degree at most \(\sqrt{18(2n-2\alpha'(G))} + 4\).
By removing the new vertices from the obtained trees, we obtain the following.
\begin{corollary}
    If \(G\) is a triangle-free graph with \(n\) vertices,
    then \(G\) can be decomposed into at most \(n - \alpha'(G)\)
    trees with maximum degree at most \(\sqrt{36(n - \alpha'(G))} + 4\).
\end{corollary}

\smallskip
\noindent
\textbf{Overview of the proof and organization of the paper.}
The proof of Theorem~\ref{thm:main} is presented in Section~\ref{sec:preliminary-main-result} and is fairly short, modulo a technical lemma.
Let \(M\) be a perfect matching of \(G\).
The idea is to use a result on clique decompositions of complete graphs (Theorem~\ref{thm:clique-decomposition}) to partition \(G\setminus M\) into spanning subgraphs \(G_1,\ldots, G_s\) of \(K_{2,\ldots,2}\),
so that each part (of the vertex partition) of \(G_i\) corresponds to an edge of \(M\),
and for distinct \(i,i'\in [s]\), \(G_i\) and \(G_{i'}\) intersect at most in one part.
Then we use a technical lemma (Lemma~\ref{lemma:dec-subgraph-k222}) to decompose each \(G_i\)
into forests that are later ``glued together'' to form the elements of the desired decomposition.
Before proving Theorem~\ref{thm:main}, we present a simple proof of the result in~\cite{botler2019decomposition}, 
which uses a somehow trivial version of Lemma~\ref{lemma:dec-subgraph-k222},
which motivates our approach (see Theorem~\ref{thm:botler2019}).
The rest of the paper is then devoted to proving Lemma~\ref{lemma:dec-subgraph-k222},
which is proved in Section~\ref{sec:main-lemma}.
Finally, in Section~\ref{sec:conclusion} we present some concluding remarks
and directions for future research. 

\smallskip
\noindent
\textbf{Notation.} 
Given a positive integer \(k\), the set \(\{1,\ldots, k\}\) is denoted by \([k]\).
Given a graph \(G\), \(V(G)\) and \(E(G)\) denote, respectively, the sets of vertices and edges of \(G\),
and we use \(v(G)\) and \(e(G)\) to denote \(|V(G)|\) and \(|E(G)|\), respectively.
Given a vertex \(u\) of \(G\), \(d_G(u)\) denotes the degree of \(u\) in \(G\).
When the graph \(G\) is clear from the context we omit the subscript.
Moreover, \(\Delta(G)\) denotes the maximum degree of \(G\), i.e., \(\Delta(G) = \max\{d(u) : u \in V(G)\}\).
We also define \(\Delta(\emptyset) = 0\).

Throughout the paper, we use \(+\) and \(-\) to add and remove edges from a graph,
i.e., \(G + e\) and \(G-e\) denote the graph obtained from \(G\) by, respectively, adding and removing the edge \(e\).
Adding an edge to \(G\) naturally adds its vertices to \(G\),
and removing an edge from \(G\) removes the vertices that may become isolated after the removal.
This notation is extended for sets of edges.

\section{Proof of the main result}\label{sec:preliminary-main-result}

In this section we present the proof of our main result,
while the proof of the main technical lemma (Lemma~\ref{lemma:dec-subgraph-k222}) is left to Section~\ref{sec:main-lemma}.

We start by presenting a simpler proof of a previous result~\cite{botler2019decomposition} 
to illustrate the technique used in this paper.
One of the first steps of our proof is to find a starting structure,
which we call a \emph{skeleton}, for the decomposition of the given graph.
Similar structures were used in~\cite{botler2019decomposition} and~\cite{CHUNG197823},
obtaining different properties. 
Here we present a slightly different statement with a proof of the structure we need for completeness.
The \emph{skeleton} is the set \(\mathcal{P}\) of edge-disjoint paths yielded by the following lemma.

\setcounter{lemma}{\thetheorem}
\stepcounter{theorem}
\begin{lemma}\label{lemma:skeleton}
    Let \(G\) be a connected graph with an even number of vertices.
    Then, there is a set \(\mathcal{P}\) of edge-disjoint induced paths of length at most \(2\)
    such that each vertex of \(G\)
    is the end vertex of precisely one element of \(\mathcal{P}\).
\end{lemma}

\begin{proof}
    The proof follows by induction on \(n = |V(G)|\).
    If \(n = 2\), then \(G\) consists of a single edge, say \(uv\).
    Then let \(P\) be the path \(uv\),
    and we take \(\mathcal{P} = \{P\}\).
    Now, suppose that \(n > 2\).
    Let \(T\) be a spanning tree of \(G\),
    and let \(u\) be any vertex of \(G\).
    Let \(v\) be a vertex that maximizes \({\rm{dist}}_T(u,v)\),
    the distance from \(u\) to \(v\) in \(T\).
    Then \(v\) is a leaf of \(T\).
    Let \(v'\) be the (unique) neighbor of \(v\) in \(T\).
    If \(v\) is the only leaf of \(T\) adjacent to \(v'\) in \(T\),
    then we take \(w = v'\) and \(P\) to be the path \(vv'\).
    If there is another leaf, say \(z\), adjacent to \(v'\) in \(T\),
    then we take \(w = z\) and \(P\) to be the path \(vv'w\),
    or the path \(vw\) if \(vw\in E(G)\).
    In both cases, \(T - v -w\) is a tree, and hence \(G' = G - v - w\) is connected.
    In particular, \(P\) is an induced path.
    By the induction hypothesis there is a set \(\mathcal{P}'\) of edge-disjoint
    induced paths of length at most \(2\) in \(G'\)
    such that each vertex of \(G'\) is the end vertex of precisely one element of \(\mathcal{P}'\).
    Then \(\mathcal{P} = \mathcal{P}'\cup\{P\}\) is the desired
    set of paths.
\end{proof}

In 2019, Botler~\cite{botler2019decomposition} proved the following result,  
for which we present a simpler proof.

\begin{theorem}\label{thm:botler2019}
    If \(G\) is a connected graph with \(n\) vertices, then \(G\) 
    can be decomposed into at most \(\lceil n/2\rceil\)
    trees with maximum degree at most \(\lceil n/2\rceil\).
\end{theorem}

\begin{proof}
    Let \(G\) and \(n\) be as above.
    If \(n\) is even, let \(G'\) be \(G\);
    and if \(n\) is odd let \(G'\) be the graph obtained by adding a new vertex \(z\) adjacent to an arbitrary vertex of \(G\).
    Let \(n' = v(G') \in \{n, n+1\}\).
    By Lemma~\ref{lemma:skeleton},
    there is a set \(\mathcal{P} = \{P_1,\ldots, P_{n'/2}\}\) of edge-disjoint induced paths of length at most \(2\)
    such that each vertex of \(G'\) is the end vertex of precisely one element of \(\mathcal{P}\).
    Let \(\mathcal{V} = \{V_1,\ldots, V_{n'/2}\}\)
    be a partition of \(V(G')\)
    in which \(V_i\) is the set of end vertices of \(P_i\), for \(i\in[n'/2]\).
    Now we show how to build trees \(T_1,\ldots, T_{n'/2}\)
    as desired.
    Start with \(T_i = P_i\) for \(i\in[n'/2]\).
    For each pair \(i,j \in [n'/2]\) with \(i < j\),
    let \(E_{i,j}\) be the set of edges of \(G'\)
    that join vertices of \(V_i\) to vertices of \(V_j\),
    and that are not in \(P_k\) for any \(k\in[n'/2]\).
    Note that \(E_{i,j}\) spans a subgraph of \(K_{2,2}\) in \(G'\).
    Then we can partition \(E_{i,j}\) into two matchings \(M_i\) and \(M_j\),
    and we add \(M_i\) to \(T_i\) and \(M_j\) to \(T_j\).
    
    We claim that \(T_1,\ldots, T_{n'/2}\) are the desired trees.
    Note that \(T_1,\ldots,T_{n'/2}\) decompose \(G'\) because
    \(\cup_{i <j} E_{i,j}\) contains all of the edges of \(G\) that are not in paths of \(\mathcal{P}\),
    and that join distinct parts in \(\mathcal{V}\),
    while, since \(\mathcal{P}\) consists of induced paths,
    the set of edges in paths of \(\mathcal{P}\) contains all the edges that join the two vertices of a same part of \(\mathcal{V}\).
    Now fix \(i\in [n'/2]\), and recall that the construction of \(T_i\) starts with \(P_i\),
    and for each \(j\in [n'/2]\setminus\{i\}\), each vertex \(u\) of \(V_j\setminus V(P_i)\)
    received at most one edge joining it to \(V_i\),
    and hence either \(u\) is not added to \(T_i\),
    or \(u\) became a leaf of \(T_i\).
    Therefore, \(T_i\) is connected and acyclic.
    Finally, note that for each \(j\in [n'/2]\setminus\{i\}\),
    each vertex \(u\) of \(V_i\) received at most one edge joining it to a vertex of \(V_j\).
    Therefore, \(d_{T_i}(u) \leq 1 + (n'/2 - 1) = n'/2\),
    as desired.

    Finally, if \(n\) is odd, then \(z\in T_i\) for some \(i\in[n'/2]\).
    In this case, we simply replace \(T_i\) by \(T_i - z\),
    or simply remove \(T_i\) if \(T_i\) consists solely of the unique edge incident to \(z\),
    and obtain a decomposition of \(G\) as desired.
\end{proof}

A further development of this strategy was taken by two of the authors~\cite{botler2025decompositions},
who proved, with the use of a computer, that the upper bound on the maximum degree of the
trees can be reduced to \(\lceil n/4\rceil + 2\).
For that, instead of considering the edges \(E_{i,j}\) as above,
they considered larger subgraphs, consisting of the edges between three parts,
and decomposed each such subgraph into forests with very specific properties.
More specifically, instead of finding the matchings \(M_i\) and \(M_j\) as in the proof of Theorem~\ref{thm:botler2019},
they showed that each subgraph \(G\) of \(K_{2,2,2}\), say with vertex partition \(\{V_1,V_2,V_3\}\),
can be decomposed into three forests \(F_1, F_2, F_3\) so that 
for each \(i\in \{1,2,3\}\),
each component of \(F_i\) contains precisely one vertex of \(V_i\),
and \(d_{F_i}(u) \leq 1\) for every \(u\in V_i\).
Moreover, for each \(i\in [3]\),
it can be specified at most one vertex \(v_i\in V(G)\setminus V_i\)
not adjacent to the vertices of \(V_i\),
such that if \(v_i\in V_j\), then \(v_j\notin V_i\), for any distinct \(i,j\in [3]\),
and \(F_i\) can be taken so that \(v_i\notin V(F_i)\).
The latter condition avoids creating cycles with the internal vertex of the paths given by Lemma~\ref{lemma:skeleton}.
The proof is then completed by showing how to decompose the graph obtained
after the removal of the edges in the general skeleton
into subgraphs of \(K_{2,2,2}\).
This is done by considering a ``reduced graph'' (a complete graph whose vertices are the parts \(V_1,\ldots, V_{n^*/2}\) above, where \(n^*\in \{n,\ldots,n+7\}\) so that \(n^*/2\equiv 1\pmod{6}\) or \(n^*/2\equiv 3 \pmod{6}\), analogously to the proof of Theorem~\ref{thm:botler2019})
and decomposing it into triangles
using a result on the triangle decomposition of cliques (see~\cite{Bose1939,Skolem1958}), perhaps by adding a few (at most $7$) dummy vertices.
Each such triangle then corresponds to a subgraph of \(K_{2,2,2}\) as above.

In this paper we develop this strategy further.
We use a different clique decomposition result 
to partition, after reserving the edges of a skeleton, a graph into subgraphs of \(K_{2,\ldots,2}\) with \(k = O(\sqrt{n})\) parts.
Then, we show how to decompose each such subgraph of \(K_{2,\ldots,2}\)
into forests \(F_1,\ldots, F_k\), so that 
for each \(i\in [k]\),
each component of \(F_i\) contains a vertex of \(V_i\), the smallest prime larger or equal to n
and \(d_{F_i}(u) \leq 3\) for every \(u\in V_i\).

\subsection{Main Theorem}\label{sec:main-theorem}

For the proof of the main result of this paper, we need two auxiliary results.
The following technical result is the main lemma of this paper and is proved in Section~\ref{sec:main-lemma}.

\setcounter{lemma}{\thetheorem}
\stepcounter{theorem}
\begin{lemma}\label{lemma:dec-subgraph-k222}
	Let \(H\) be a spanning subgraph of \(K_{2,\ldots,2}\) whose parts are \(V_1,\ldots, V_k\).
    Let \(V_i = \{x_i,y_i\}\), for \(i\in[k]\),
    and let \(M\) be the matching \(\{x_iy_i : i\in [k]\}\).
    If \(G = H\cup M\) is triangle-free,
    then $H$ can be decomposed into $k$ forests $F_1,\ldots,F_k$ so that for each $i \in [k]$ the following hold.
	
	\begin{enumerate}[label=(\roman*), ref=(\roman*), leftmargin=*]
		
		\item $d_{F_i}(u) \leq 3$ for each $u \in V_i$; and\label{condition:root-degree}
		
        \item \(F_i + x_iy_i\) is a tree.		\label{condition:tree}
	\end{enumerate}
	Equivalently, \(G\) can be decomposed into trees \(T_1,\ldots, T_k\)
    such that for each \(i\in [k]\), we have \(d_{T_i}(x_i),d_{T_i}(y_i)\leq 4\) and \(x_iy_i\in E(T_i)\).
\end{lemma}

We observe that a forest \(F_i\) yielded by Lemma~\ref{lemma:dec-subgraph-k222} may be empty,
in which case we have \(d_{F_i}(u) = 0\) for \(u\in V_i\).

We also need the following result on designs\footnote{A \((v,k,\lambda)\)-balanced incomplete block design (\((v,k,\lambda)\)-BIBD) is a pair \((X,\mathcal{A})\) in which (i) \(|X| = v\); (ii) every element of \(\mathcal{A}\) is a subset of \(X\) of cardinality \(k\); and (iii) each pair of distinct elements of \(X\) is contained in exactly \(\lambda\) elements of \(\mathcal{A}\).}, which, in this case, can be understood as decompositions of complete graphs into cliques (see, e.g., \cite[Theorem 5.4]{StinsonCombinatorialDesigns}).

\begin{theorem}\label{thm:clique-decomposition}
    If \(q\) is a prime power,
    then \(K_{q^2}\) admits a decomposition into copies of \(K_q\).
\end{theorem}

Now, we can prove our main theorem.

\maintheorem*

\begin{proof}
    Let \(G\) and \(n\) be as in the statement.
    If \(n = 2\), then \(E(G)\) consists of only one (matching) edge, and the decomposition is trivial.
    Thus, we may assume \(n\geq 4\).
    Let \(r\) be the minimum integer for which \(\sqrt{n/2} \leq 2^r\),
    and put \(q = 2^r\).
    We have
    \[
        \sqrt{n/2} \leq q < 2\sqrt{n/2} = \sqrt{2n}.
    \]
    Now, let \(N = 2q^2 \geq n\).
    Let \(G^*\) be a graph obtained from \(G\) by adding a matching \(M'\) on \(N-n\) new vertices.
    Then \(G^*\) is a triangle-free graph with precisely \(N\) vertices and contains a perfect matching say \(M^* = \{x_iy_i : i\in [N/2]\}\).
    Let \(\mathcal{V} = \{V_1,\ldots, V_{N/2}\}\) be the partition of \(V(G^*)\)
    in which \(V_i = \{x_i,y_i\}\) for \(i\in [N/2]\).
    Let \(G' = G^*\setminus M^*\).
    Now, consider the auxiliary complete graph \(H\) with vertex set \([N/2] = [q^2]\),
    i.e., each vertex of \(H\) corresponds to an element of \(\mathcal{V}\).
    Now, by Theorem~\ref{thm:clique-decomposition},
    \(H\) admits a \(K_{q}\)-decomposition \(\mathcal{D} = \{C_1,\ldots, C_s\}\).
    Now, for each \(i\in [s]\), let \(M_i\subseteq M^*\)
    be the set of elements of \(M^*\) corresponding to vertices of \(C_i\),
    and let \(G_i\) be the subgraph of \(G'\) induced by
    the parts in \(\mathcal{V}\) corresponding to the vertices of \(C_i\).
    Note that \(G_i \cup M_i\) is a subgraph of \(G^*\) and hence it is triangle-free.
    Therefore, by Lemma~\ref{lemma:dec-subgraph-k222},
    \(G_i\) admits a decomposition \(\mathcal{D}_i = \{F_{i,j} : j\in V(C_i)\}\)
    into \(q\) forests such that \(d_{F_{i,j}}(u) \leq 3\) for every \(u \in V_j\),
    and \(F_{i,j} + x_jy_j\) is a tree,
    where \(j\in V(C_i)\).
    Since \(G_i\) has \(2q\) vertices, we also have \(d_{F_{i,j}}(u) \leq 2q-1\)
    for every \(u\in V(G_i)\setminus V_j\).

    Note that given \(i\in [s]\) and \(j\in V(C_i)\),
    the forest \(F_{i,j}\) contains only vertices in \(\cup_{\ell\in V(C_i)}V_\ell\).
    Also, for every vertex \(u\in V(F_{i,j})\), there is a path in \(F_{i,j}\) that
    joins \(u\) to some vertex in $\{x_j,y_j\}$.
    Now, for each \(j\in [N/2]\), let \(I_j\) be the indices of the cliques in \(\mathcal{D}\)
    that contain~\(j\),
    and put \(T_j = x_jy_j \cup \bigcup_{\ell\in I_j} F_{\ell,j}\).
    In what follows, we show that the graphs in \(\mathcal{T}^0 = \{T_1,\ldots,T_{N/2}\}\) 
    are trees with maximum degree at most \(3\sqrt{2n} + 4\).

    Fix \(j\in [N/2]\).
    First, we prove that \(T_j\) is a tree.
    Since \(C_i\) is a clique for \(i\in [s]\),
    each two elements of \(\mathcal{D}\) intersect in at most one vertex,
    and hence two cliques \(C_i\) and \(C_{i'}\) with \(i,i'\in I_j\)
    intersect precisely at \(j\).
    This implies that there is no path in \(T_j\) starting in \(V_j\),
    passing through vertices in \(V(G_i)\setminus V_j\),
    and then through vertices in \(V(G_{i'})\setminus V_j\),
    and returning to \(V_j\).
    Therefore, \(T_j\) has no cycles.
    Since \(x_jy_j\) connects the two vertices in \(V_j\),
    and \(F_{i,j}\) connects each of its vertices to precisely one vertex of \(V_j\),
    \(T_j\) is connected.
    Therefore, \(T_j\) is a tree as desired (see Figure~\ref{fig:main-theorem-tree}).

    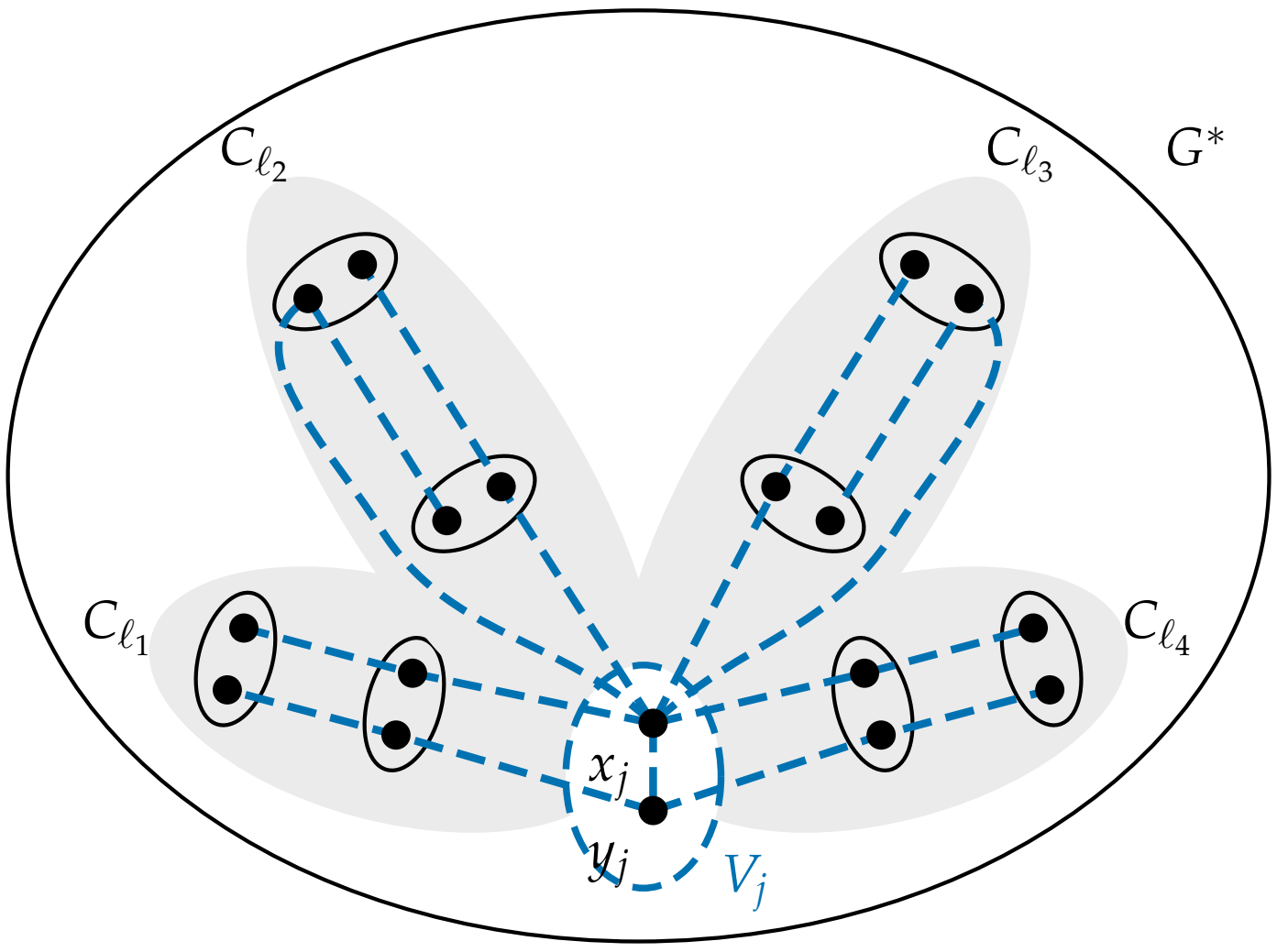
\begin{figure}[H]
    \centering
\begin{tikzpicture}[
    scale=0.7,
    every node/.style={font=\small},
    colorJ/.style={draw={rgb,255:red,0;green,114;blue,178}, dash pattern=on 6pt off 3pt},
    edgeJ/.style={colorJ, line width=1.6pt},
    setJ/.style={colorJ, line width=1.4pt},
    labelJ/.style={text={rgb,255:red,0;green,114;blue,178}},
    setOther/.style={black, line width=0.8pt},
    cliqueFill/.style={fill=black!8},
    unknown/.style={circle, fill=black, inner sep=0pt, minimum size=6pt},
]
    \coordinate (xj) at (0.15, 0.45);
    \coordinate (yj) at (0.15,-0.45);

    \draw[black, line width=0.8pt] (0,3.0) ellipse (6.5cm and 4.8cm);
    \node at (5.75,6.4) {$G^*$};

    \begin{scope}[rotate=75]
        \fill[cliqueFill] (0,2.68) ellipse (1.25cm and 2.52cm);
        \draw[setOther] (0,2.5) ellipse (0.7cm and 0.38cm);
        \draw[setOther] (0,4.3) ellipse (0.7cm and 0.38cm);
        \node at (0,5.55) {$C_{\ell_1}$};
        \coordinate (p165)  at (-0.33,2.5);
        \coordinate (pp165) at ( 0.33,2.5);
        \coordinate (q165)  at (-0.33,4.3);
        \coordinate (qq165) at ( 0.33,4.3);
    \end{scope}

    \begin{scope}[rotate=32]
        \fill[cliqueFill] (0,3.62) ellipse (1.25cm and 3.47cm);
        \draw[setOther] (0,3.2) ellipse (0.7cm and 0.38cm);
        \draw[setOther] (0,5.9) ellipse (0.7cm and 0.38cm);
        \node at (0,7.45) {$C_{\ell_2}$};
        \coordinate (p122)  at (-0.33,3.2);
        \coordinate (pp122) at ( 0.33,3.2);
        \coordinate (q122)  at (-0.33,5.9);
        \coordinate (qq122) at ( 0.33,5.9);
    \end{scope}

    \begin{scope}[rotate=-32]
        \fill[cliqueFill] (0,3.62) ellipse (1.25cm and 3.47cm);
        \draw[setOther] (0,3.2) ellipse (0.7cm and 0.38cm);
        \draw[setOther] (0,5.9) ellipse (0.7cm and 0.38cm);
        \node at (0,7.45) {$C_{\ell_3}$};
        \coordinate (p58)  at (-0.33,3.2);
        \coordinate (pp58) at ( 0.33,3.2);
        \coordinate (q58)  at (-0.33,5.9);
        \coordinate (qq58) at ( 0.33,5.9);
    \end{scope}

    \begin{scope}[rotate=-75]
        \fill[cliqueFill] (0,2.68) ellipse (1.25cm and 2.52cm);
        \draw[setOther] (0,2.5) ellipse (0.7cm and 0.38cm);
        \draw[setOther] (0,4.3) ellipse (0.7cm and 0.38cm);
        \node at (0,5.55) {$C_{\ell_4}$};
        \coordinate (p15)  at (-0.33,2.5);
        \coordinate (pp15) at ( 0.33,2.5);
        \coordinate (q15)  at (-0.33,4.3);
        \coordinate (qq15) at ( 0.33,4.3);
    \end{scope}

    \filldraw[fill=white, setJ] (0.05,-0.1) ellipse (0.8cm and 1.15cm);
    \node[labelJ] at (1.1,-1.2) {$V_j$};

    \draw[edgeJ] (yj) -- (p165) -- (q165);
    \draw[edgeJ] (xj) -- (pp165) -- (qq165);
    \draw[edgeJ] (xj) -- (pp122) -- (qq122);
    \draw[edgeJ] (xj) to[out=137, in=-58] (-2.66,2.46) to[out=122, in=212] (q122) -- (p122);
    \draw[edgeJ] (xj) -- (p58) -- (q58);
    \draw[edgeJ] (xj) to[out=43, in=-122] (2.66,2.46) to[out=58, in=-32] (qq58) -- (pp58);
    \draw[edgeJ] (xj) -- (p15) -- (q15);
    \draw[edgeJ] (yj) -- (pp15) -- (qq15);
    \draw[edgeJ] (xj) -- (yj);
    \node[unknown] at (p165) {};
    \node[unknown] at (pp165) {};
    \node[unknown] at (q165) {};
    \node[unknown] at (qq165) {};
    \node[unknown] at (p122) {};
    \node[unknown] at (pp122) {};
    \node[unknown] at (q122) {};
    \node[unknown] at (qq122) {};
    \node[unknown] at (p58) {};
    \node[unknown] at (pp58) {};
    \node[unknown] at (q58) {};
    \node[unknown] at (qq58) {};
    \node[unknown] at (p15) {};
    \node[unknown] at (pp15) {};
    \node[unknown] at (q15) {};
    \node[unknown] at (qq15) {};
    \node[unknown, label={[xshift=2pt]below left:{$x_j$}}] at (xj) {};
    \node[unknown, label={[xshift=2pt]below left:{$y_j$}}] at (yj) {};
\end{tikzpicture}
    \caption{The tree \(T_j = x_jy_j \cup \bigcup_{\ell\in I_j} F_{\ell,j}\).
    Each shaded region corresponds to a clique \(C_\ell\) of \(\mathcal{D}\) with \(\ell\in I_j\),
    and contains the forest \(F_{\ell,j}\) given by Lemma~\ref{lemma:dec-subgraph-k222}.
    Since any two cliques in \(\mathcal{D}\) share at most one vertex,
    distinct forests \(F_{\ell,j}\), \(F_{\ell,j'}\) with \(j,j'\in I_j\) intersect precisely at vertices of \(V_j\).}
    \label{fig:main-theorem-tree}
\end{figure}

    Now, we prove that \(\Delta(T_j) \leq 3\sqrt{2n}+4\).
    Observe that each \(j\in [N/2]\) belongs to precisely \((q^2-1)/(q-1) = q+1\) cliques of \(\mathcal{D}\), and hence \(|I_j| =  q+1\).
    Let \(u \in V_j\).
    Since \(d_{F_{i,j}}(u) \leq 3\) for every \(i\in I_j\),
    and \(d_{x_jy_j}(u) = 1\),
    we have \(d_{T_j}(u) \leq 1 + 3|I_j| \leq 1 + 3(q+1) \leq 3\sqrt{2n} + 4\).
    If \(u\in V(T_j)\setminus V_j\),
    then \(d_{T_j}(u) = d_{F_{i,j}}(u)\) for some \(i\in I_j\),
    and hence \(d_{T_j}(u)  \leq 2q-1 < 2\sqrt{2n}\).

    Finally, recall that \(G^*\) was obtained from \(G\) by adding a matching \(M'\)
    with \(N-n\) new vertices.
    By construction of \(G^*\),
    we have that \(M^*\) must contain \(M'\).
    Let \(M' = \{e_1,\ldots, e_{(N-n)/2}\}\).
    Now, for \(\ell\in [(N-n)/2]\), let \(T_\ell^*\) be the element of \(\mathcal{T}^0\)
    that contains \(e_\ell\),
    which consists only of \(e_\ell\) because \(e_\ell\) is an isolated edge in \(G^*\).
    Let \(\mathcal{T} = \mathcal{T}^0\setminus \{T_1^*,\ldots,T_{(N-n)/2}^*\}\).
    We have 
    \[
    |\mathcal{T}| = N/2 - (N-n)/2
    = n/2.
    \]
    Therefore \(\mathcal{T}\) is the desired decomposition.
\end{proof}

\section{Auxiliary decomposition}\label{sec:main-lemma}

In this section, we prove the main technical lemma of this paper (Lemma~\ref{lemma:dec-subgraph-k222}).
Such a lemma allows us to decompose subgraphs of \(K_{2,\ldots,2}\)
into forests with specific properties used to ``glue'' 
them properly in the proof of Theorem~\ref{thm:main}.
For that we introduce the following concept of representative system.
Let \(H\) be a spanning subgraph of \(K_{2,\ldots,2}\) whose parts are \(V_1,\ldots, V_k\), and
let \(\mathcal{R} = (R_1,\ldots, R_k)\) be an indexed set of edge-disjoint subgraphs of \(H\) with no trivial components,
i.e., such that each component of \(R_i\) contains at least one edge for each \(i\in [k]\);
and let \(\mathcal{L} = (L_1,\ldots, L_k)\) be an indexed partition of \(V(H)\) into (disjoint) pairs,
i.e., we have \(|L_i| = 2\) for \(i\in [k]\), \(L_i \cap L_j = \emptyset\) for \(i,j\in [k]\) with \(i \neq j\),
and \(V(H) = \cup_{i\in [k]} L_i\).
We say that \(\mathcal{S} = (\mathcal{R},\mathcal{L})\) is a \emph{representative system} for \(H\)
if for each \(i\in [k]\) and each \(z\in L_i\setminus V_i\) there is a path in \(R_i\)
that joins \(z\) to a vertex of \(V_i\).
If \((\mathcal{R},\mathcal{L})\) is a representative system for \(H\) and \(i\in [k]\),
we say that $V_i$ is \emph{represented} by 
$L_i$ through the \emph{representative subgraph} $R_i$,
and we say the vertices of \(V_i\) are the \emph{roots} of \(R_i\).
We note that the \(L_i\) may be distinct from \(V_i\) (for each \(i\in [k]\)).
In fact, the choice of \(\mathcal{L}\) made in the proof of Lemma~\ref{lemma:dec-subgraph-k222}
aims, among other things, minimizing \(\sum_{i\in [k]} |V_i\cap L_i|\).
Moreover, by definition, 
we have $|V_i \cap L_i| \in \{0,1,2\}$ for every $i \in [k]$.

Now, let \(\calS = (\mathcal{R},\mathcal{L})\) be a representative system for a graph \(H\) as above.
Given \(i\in [k]\), 
we say that a vertex $u \in V_i$ is a \emph{self-representative} if $u\in L_i$. 
In this case, we say that $u$ is a self-representative of $V_i$. 
If \(u\in L_i\) and \(u\) is not a self-representative,
we say that \(u\) is a \emph{formal representative} (of \(V_i\)).
We denote by \(E^*(\calS)\) the set of edges of \(H\) not in \(\cup_{i\in[k]} E(R_i)\);
and for (not necessarily distinct) $i, j \in [k]$,
we denote by $E^*(i,j)$ the set of edges in \(E^*(\calS)\) that join a vertex of \(L_i\) to a vertex of \(L_j\).
Note that $|E^*(i,j)| \leq 4$ and $|E^*(i,i)| \leq 1$.  
We often refer to the indices in \([k]\) as \emph{colors};
the edges in \(R_i\) as the \emph{edges colored with color \(i\)};
and the edges in \(E^*(\calS)\) as the \emph{uncolored} edges.

For ease of reading in all formats, 
in the figures throughout the text, 
the sets \(L_i\) and \(L_j\) and the edges colored with colors $i$ and $j$ are illustrated, respectively, 
in red dotted and in blue dashed patterns, 
while the edges in \(E^*(\calS)\) are illustrated in solid black.
Moreover, the shape of each vertex indicates its role in the representative system:
self-representatives are illustrated as squares (\(\blacksquare\)), 
formal representatives as diamonds (\(\blacklozenge\)), 
and vertices whose role is unknown or irrelevant to the argument as large dots (\(\bullet\)).
Finally, wavy lines illustrate paths of unspecified length.

\subsection{Building a special representative system}
Throughout this section, \(H\) is a spanning subgraph of \(K_{2,\ldots,2}\) whose parts are \(V_1,\ldots, V_k\)  as above.
Suppose that \(\calS = (\mathcal{R},\mathcal{L})\) is a representative system for \(H\),
let \(\mathcal{R} = (R_1,\ldots, R_k)\), \(\mathcal{L} = (L_1,\ldots, L_k)\), 
and put \(V_i = \{x_i,y_i\}\) for \(i\in[k]\).
In what follows, we say that an edge \(uv\) is a \emph{trapped} edge of \(\calS\) 
if there are distinct \(i,j\in [k]\)
such that \(u \in V_i \cap L_j\) and \(v\in V_j\cap L_i\),
and given \(i\in [k]\), we denote by \(\totaltrapped(R_i)\) the number of trapped edges (of \(\calS\)) in \(R_i\).
Moreover, given \(i\in [k]\), we denote by \(\totalcomp(R_i)\) the number of components of \(R_i\) \emph{that contain vertices of \(L_i\)}. 
Although \(R_i\) was defined as a subgraph without trivial components,
if some vertex \(u\in L_i\) is not a vertex of \(R_i\) (e.g., when \(u_i\in V_i\cap L_i\) and no edge of \(R_i\) is incident to \(u\)), then we count it as a component.
In particular, we always have \(1\leq \totalcomp(R_i)\leq 2\).
We emphasize that not every (connected) component of \(R_i\) contributes to \(\totalcomp(R_i)\).
In other words, if the vertices of $L_i$ are in the same component of $R_i$, then $c(R_i)=1$, and $c(R_i)=2$ otherwise. 
We use the following parameters for a representative system.
\begin{enumerate}[label=(\alph*), ref=(\alph*), leftmargin=*]
    \item \(\ar(\calS)\) denotes the total number of self-representatives of \(\calS\),
i.e.,  \(\ar(\calS) = \sum_{i \in [k]} | V_i \cap L_i |\);

    \item \(\e(\calS)\) denotes the total number of edges in the elements of \(\calS\), i.e., \(\e(\calS) = \sum_{i\in [k]} e(R_i)\);

    \item \(\totaltrapped(\calS)\) denotes the total number of trapped edges in \(\calS\),
    i.e., \(\totaltrapped(\calS) = \sum_{i\in [k]}\totaltrapped(R_i)\);

    \item \label{def:total_components}\(\totalcomp(\calS)\) denotes the total number of components of \(\calS\), i.e., 
     \(\totalcomp(\calS) = \sum_{i\in[k]} \totalcomp(R_i)\);
    
    \item \(\totaldelta(\calS)\) denotes the total maximum degree of \(\calS\), i.e., \(\totaldelta(\calS) = \sum_{i\in [k]} \Delta(R_i)\).

\end{enumerate}

Now we can prove Lemma~\ref{lemma:dec-subgraph-k222}.

\begin{proof}[Proof of Lemma~\ref{lemma:dec-subgraph-k222}]
This proof consists of two parts.
In Part 1, we build a special representative system,
which allows us to ``reroute'' the roots to the representatives,
giving an initial partial coloring of the edges of \(H\);
and in Part 2 we color the remaining edges
so that for each \(i\in [k]\),
most of the edges colored with color \(i\) (in Part 2) are incident to the formal representatives of \(V_i\), i.e., the vertices in \(L_i\setminus V_i\), 
and not to their roots,
in order to guarantee Lemma~\ref{lemma:dec-subgraph-k222}\ref{condition:root-degree}.
The choice of the representative system guarantees that each obtained graph is acyclic.
In Part 1, we choose a representative system that is minimum with respect to a special objective function, and present several properties (Claims~\ref{claim:struct_self_representative}--\ref{claim:edge-formal-to-root-new}) implied by this minimality;
in Part 2, we use the properties obtained in Part 1, and do not utilize the minimality argument anymore.
We stress that the edges in \(M\) are never colored during the process.
On the contrary, we understand \(x_iy_i\) as colored with color \(i\) from the start.

\smallskip
\noindent
\textbf{Part 1.} 
In what follows, we build a special representative system for \(H\). 
Observe that if we set $R_i^0 = \emptyset$ and \(L_i^0 = V_i\) for every $i \in [k]$, 
then \(\big((R_1^0,\ldots, R_k^0), (L_1^0,\ldots,L_k^0)\big)\) is a (trivial) representative system for \(H\).
Now, let \(\mathcal{S}\)
be a representative system for \(H\) 
that lexicographically minimizes
\[
\big(
{\ar(\calS)},
{\e(\cal{S})},
{-\totaltrapped(\calS)},
{\totalcomp(\calS)},
{\totaldelta (\calS)}
\big),
\]
among all representative systems for \(H\). 
In what follows, we present a series of claims
stating useful properties of such a \emph{minimum} representative system.
For that let \(\mathcal{S} = (\mathcal{R},\mathcal{L})\) with
\(\mathcal{R} = \{R_1,\ldots,R_k\}\) and \(\mathcal{L} = \{L_1,\ldots, L_k\}\).

The next claim shows that there are only a few uncolored edges joining two self-representatives.
\begin{claim}\label{claim:struct_self_representative}
    There is no cycle in \(E^*(\calS)\) containing only self-representatives.
\end{claim}

\begin{proof}
    Suppose, for a contradiction, that \(E^*(\calS)\) has a cycle \(a_1 \cdots a_\ell a_1\) in which \(a_j\) is a self-representative for \(j\in [\ell]\).
    Let \(\mathcal{S}'\) be the representative system of \(H\)
    obtained from \(\mathcal{S}\) as follows.
    For \(j\in [\ell]\) let \(i\in [k]\) be such that \(a_j\in V_i\),
    add \(a_ja_{j+1}\) to \(R_i\), 
    and replace \(a_j\) by \(a_{j+1}\) in \(L_i\)
    (indices taken modulo~\(\ell\)).
    Note that since \(V_i\) is an independent set of \(H\) for every \(i\in [k]\),
    then \(a_{j+1}\notin V_{i}\).
    Therefore \(\ar(\mathcal{S}') = \ar(\mathcal{S}) - \ell\),
    a contradiction to the choice of \(\mathcal{S}\).
\end{proof}

In what follows, given \(u\in V(H)\) and a set \(X\subseteq V(H)\),
we denote by \(d_X(u)\) (resp. \(d^*_X(u)\))
the number of edges of \(G\) (resp. the number of edges of \(E^*(\mathcal{S})\))
that join \(u\) to a vertex of \(X\).
The next two claims show that only a few uncolored edges remain joining
two sets of representatives when one of these sets contains a self-representative.

\begin{claim}\label{claim:self-representative-degree}
Let $i,j \in [k]$ be such that \(i\neq j\).
If \(a\in L_i\) is a self-representative,
then \(d^*_{L_j}(a) \leq 1\).
\end{claim}

\begin{proof}
Let $L_j = \{b, b'\}$,
and suppose, for contradiction, that $ab, ab' \in E^*(i,j)$.
Let \(\mathcal{S}'\) be the representative system of \(H\)
obtained from \(\mathcal{S}\) by
(i) adding $ab$ to $R_i$, 
and $ab'$ to $R_j$; and 
(ii) moving \(a\) from \(L_i\) to \(L_j\),
and \(b\) from \(L_j\) to \(L_i\) (see Figure~\ref{fig:self-representative-degree}).
Observe that by (i), since \(a\in V_i\), 
\(R_i\) contains a path joining \(b\) to \(V_i\) in \(\calS'\). 
Analogously, \(R_j\) contains a path that joins \(a\) to \(V_j\) in \(\mathcal{S}'\).
Now, since \(a\) is a self-representative of \(V_i\)  in \(\mathcal{S}\), 
we have $a \in V_i$, and hence $a \notin V_j$.
Thus \(a\) is a formal representative of \(V_j\) in \(\mathcal{S}'\).
Moreover, since $ab \in E(H)$ and \(V_i\) is an independent set of \(H\), we have $b \notin V_i$,
and hence \(b\) is a formal representative of \(V_i\) in \(\mathcal{S}'\).
Therefore, we have \(\ar(\mathcal{S}') \leq \ar(\mathcal{S}) - 1\),
a contradiction to the choice of \(\mathcal{S}\).
\end{proof}

\begin{figure}[H]
    \centering
    \begin{subfigure}[b]{0.45\textwidth}
        \centering
	\begin{tikzpicture}[
	    every node/.style={font=\small},
	    colorI/.style={draw={rgb,255:red,213;green,94;blue,0}, line cap=round, dash pattern=on 0pt off 3.5pt},
	    colorJ/.style={draw={rgb,255:red,0;green,114;blue,178}, dash pattern=on 6pt off 3pt},
	    edgeI/.style={colorI, line width=2.2pt},
	    edgeJ/.style={colorJ, line width=1.6pt},
	    edgeStar/.style={black, line width=1.2pt},
	    setI/.style={colorI, line width=1.8pt},
	    setJ/.style={colorJ, line width=1.4pt},
	    labelI/.style={text={rgb,255:red,213;green,94;blue,0}},
	    labelJ/.style={text={rgb,255:red,0;green,114;blue,178}},
	    selfrep/.style={rectangle, fill=black, inner sep=0pt, minimum size=6.5pt}, 
	    formalrep/.style={diamond, fill=black, inner sep=0pt, minimum size=9pt},     
	    unknown/.style={circle, fill=black, inner sep=0pt, minimum size=6pt},       
	    ]
	    \draw[setI] (0,0) ellipse (1.0cm and 1.7cm);
	    \node[labelI] at (0,-2.05) {$L_i$};
	    \draw[setJ] (4,0) ellipse (1.0cm and 1.7cm);
	    \node[labelJ] at (4,-2.05) {$L_j$};

	    \node[selfrep, label=above:{$a\in V_i$}] (a)  at (0, 0.6)  {};
	    \node[unknown, label=right:{$b$}]        (b)  at (4, 0.6)  {};
	    \node[unknown, label=right:{$b'$}]       (b2) at (4,-0.6)  {};

	    \draw[edgeStar] (a) -- (b);
	    \draw[edgeStar] (a) -- (b2);
	\end{tikzpicture}
        \caption{}
        \label{fig:self-representative-degree-before}
    \end{subfigure}
    \hfill
    \begin{subfigure}[b]{0.45\textwidth}
        \centering
	\begin{tikzpicture}[
	    every node/.style={font=\small},
	    colorI/.style={draw={rgb,255:red,213;green,94;blue,0}, line cap=round, dash pattern=on 0pt off 3.5pt},
	    colorJ/.style={draw={rgb,255:red,0;green,114;blue,178}, dash pattern=on 6pt off 3pt},
	    edgeI/.style={colorI, line width=2.2pt},
	    edgeJ/.style={colorJ, line width=1.6pt},
	    edgeStar/.style={black, line width=1.2pt},
	    setI/.style={colorI, line width=1.8pt},
	    setJ/.style={colorJ, line width=1.4pt},
	    labelI/.style={text={rgb,255:red,213;green,94;blue,0}},
	    labelJ/.style={text={rgb,255:red,0;green,114;blue,178}},
	    selfrep/.style={rectangle, fill=black, inner sep=0pt, minimum size=6.5pt}, 
	    formalrep/.style={diamond, fill=black, inner sep=0pt, minimum size=9pt},     
	    unknown/.style={circle, fill=black, inner sep=0pt, minimum size=6pt},       
	]
	    \draw[setI] (0,0) ellipse (1.0cm and 1.7cm);
	    \node[labelI] at (0,-2.05) {$L_i$};
	    \draw[setJ] (4,0) ellipse (1.0cm and 1.7cm);
	    \node[labelJ] at (4,-2.05) {$L_j$};

	    \node[formalrep, label=left:{$b$}]          (b)  at (0, 0.6)  {};
	    \node[formalrep, label=above:{$a\in V_i$}]  (a)  at (4, 0.6)  {};
	    \node[unknown,   label=right:{$b'$}]        (b2) at (4,-0.6)  {};

	    \draw[edgeI] (a) -- (b);   
	    \draw[edgeJ] (a) -- (b2);  
	\end{tikzpicture}
        \caption{}
        \label{fig:self-representative-degree-after}
    \end{subfigure}
    \caption{The exchange in the proof of Claim~\ref{claim:self-representative-degree}:
    \(ab\) is added to \(R_i\), \(ab'\) is added to \(R_j\), and \(a\) and \(b\) swap sets.
    \subref{fig:self-representative-degree-before} illustrates \(L_i\) and \(L_j\) in \(\calS\);
    \subref{fig:self-representative-degree-after} illustrates \(L_i\) and \(L_j\) in \(\calS'\).}
    \label{fig:self-representative-degree}
\end{figure}
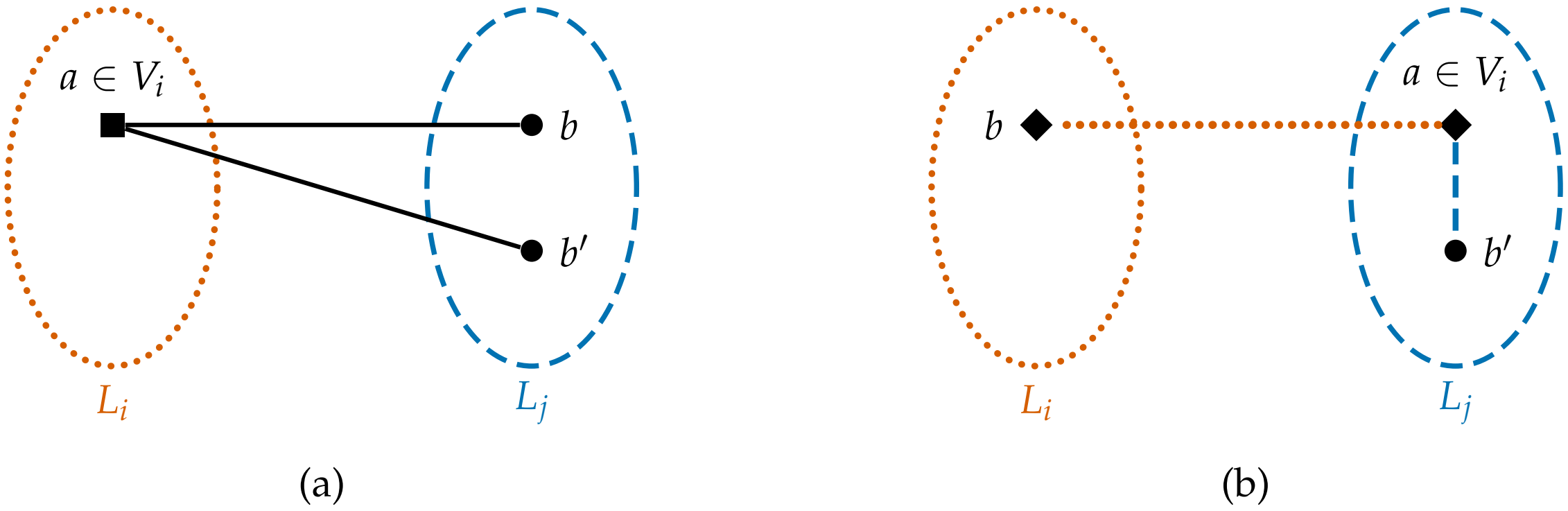

\begin{claim}\label{claim:degree-to-self-representative}
Let $i,j \in [k]$ be such that \(i\neq j\).
If \(V_i\) has a self-representative,
then \(d^*_{L_i}(b) \leq 1\) for every \(b\in L_j\).
\end{claim}

\begin{proof}
Let \(L_i = \{a,a'\}\) and $b \in L_j$,
where \(a\) is a self-representative of \(V_i\),
and suppose, for contradiction, that $ab, a'b \in E^*(i,j)$.
Let \(\mathcal{S}'\) be the representative system of \(H\)
obtained from \(\mathcal{S}\) by
(i) adding $ab$ to $R_j$, 
and $a'b$ to $R_i$; and
(ii) moving \(a\) from \(L_i\) to \(L_j\),
and \(b\) from \(L_j\) to \(L_i\) (see Figure~\ref{fig:degree-to-self-representative}).
By (i), since \(R_j\) contains a path that joins \(b\) to \(V_j\) in \(\calS\),
or \(b\in V_j\), \(R_j\) contains a path that joins \(a\) to \(V_j\) in \(\calS'\).
Analogously, \(R_i\) contains a path that joins \(b\) to \(V_i\) in \(\calS'\).
Now, since \(a\) is a self-representative of \(V_i\), 
we have $a \in V_i$, and hence $a \notin V_j$.
Moreover, since $ab \in E(H)$ and \(V_i\) is an independent set of \(H\), we have $b \notin V_i$.
Thus, in \(\mathcal{S}'\),
\(a\) and \(b\) are formal representatives, respectively, of \(V_j\) and \(V_i\).
Therefore, we have \(\ar(\mathcal{S}') \leq \ar(\mathcal{S}) - 1\),
a contradiction to the choice of \(\mathcal{S}\).
\end{proof}

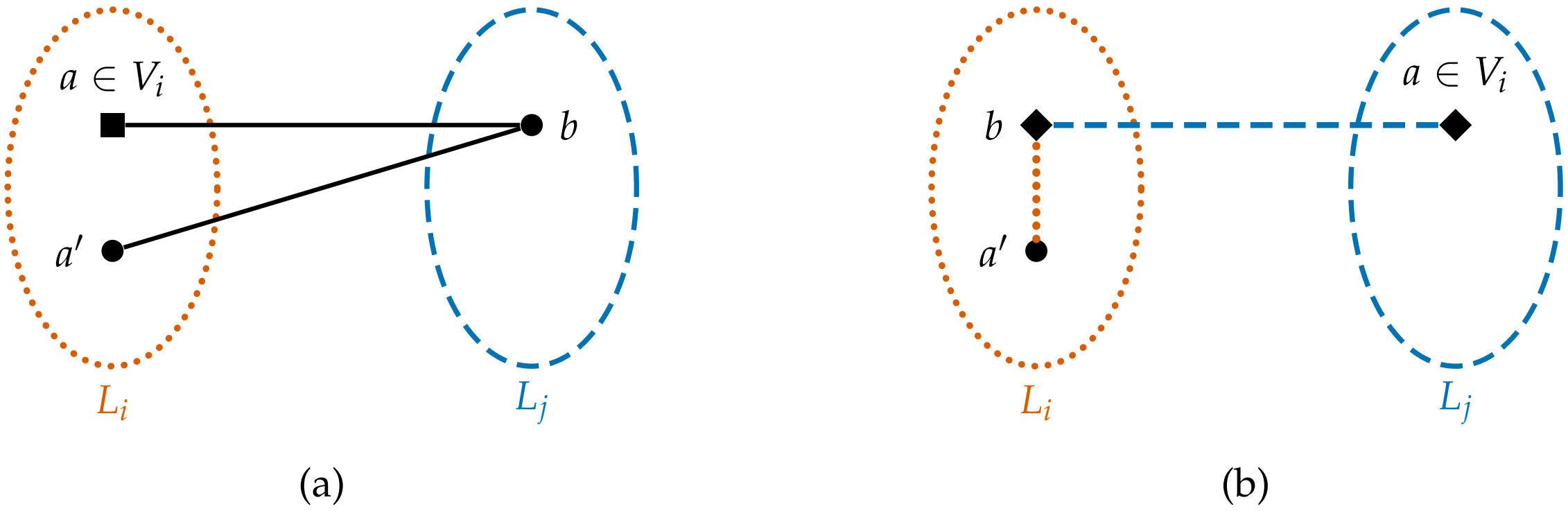
\begin{figure}
    \centering
    \begin{subfigure}[b]{0.45\textwidth}
        \centering
	\begin{tikzpicture}[
	    every node/.style={font=\small},
	    colorI/.style={draw={rgb,255:red,213;green,94;blue,0}, line cap=round, dash pattern=on 0pt off 3.5pt},
	    colorJ/.style={draw={rgb,255:red,0;green,114;blue,178}, dash pattern=on 6pt off 3pt},
	    edgeI/.style={colorI, line width=2.2pt},
	    edgeJ/.style={colorJ, line width=1.6pt},
	    edgeStar/.style={black, line width=1.2pt},
	    setI/.style={colorI, line width=1.8pt},
	    setJ/.style={colorJ, line width=1.4pt},
	    labelI/.style={text={rgb,255:red,213;green,94;blue,0}},
	    labelJ/.style={text={rgb,255:red,0;green,114;blue,178}},
	    selfrep/.style={rectangle, fill=black, inner sep=0pt, minimum size=6.5pt}, 
	    formalrep/.style={diamond, fill=black, inner sep=0pt, minimum size=9pt},     
	    unknown/.style={circle, fill=black, inner sep=0pt, minimum size=6pt},       
	]
	    \draw[setI] (0,0) ellipse (1.0cm and 1.7cm);
	    \node[labelI] at (0,-2.05) {$L_i$};
	    \draw[setJ] (4,0) ellipse (1.0cm and 1.7cm);
	    \node[labelJ] at (4,-2.05) {$L_j$};

	    \node[selfrep, label=above:{$a\in V_i$}] (a)  at (0, 0.6)  {};
	    \node[unknown, label=left:{$a'$}]        (a2) at (0,-0.6)  {};
	    \node[unknown, label=right:{$b$}]        (b)  at (4, 0.6)  {};

	    \draw[edgeStar] (a)  -- (b);
	    \draw[edgeStar] (a2) -- (b);
	\end{tikzpicture}
        \caption{}
        \label{fig:degree-to-self-representative-before}
    \end{subfigure}
    \hfill
    \begin{subfigure}[b]{0.45\textwidth}
        \centering
	\begin{tikzpicture}[
	    every node/.style={font=\small},
	    colorI/.style={draw={rgb,255:red,213;green,94;blue,0}, line cap=round, dash pattern=on 0pt off 3.5pt},
	    colorJ/.style={draw={rgb,255:red,0;green,114;blue,178}, dash pattern=on 6pt off 3pt},
	    edgeI/.style={colorI, line width=2.2pt},
	    edgeJ/.style={colorJ, line width=1.6pt},
	    edgeStar/.style={black, line width=1.2pt},
	    setI/.style={colorI, line width=1.8pt},
	    setJ/.style={colorJ, line width=1.4pt},
	    labelI/.style={text={rgb,255:red,213;green,94;blue,0}},
	    labelJ/.style={text={rgb,255:red,0;green,114;blue,178}},
	    selfrep/.style={rectangle, fill=black, inner sep=0pt, minimum size=6.5pt}, 
	    formalrep/.style={diamond, fill=black, inner sep=0pt, minimum size=9pt},     
	    unknown/.style={circle, fill=black, inner sep=0pt, minimum size=6pt},       
	]
	    \draw[setI] (0,0) ellipse (1.0cm and 1.7cm);
	    \node[labelI] at (0,-2.05) {$L_i$};
	    \draw[setJ] (4,0) ellipse (1.0cm and 1.7cm);
	    \node[labelJ] at (4,-2.05) {$L_j$};

	    \node[formalrep, label=left:{$b$}]          (b)  at (0, 0.6)  {};
	    \node[unknown,   label=left:{$a'$}]         (a2) at (0,-0.6)  {};
	    \node[formalrep, label=above:{$a\in V_i$}]  (a)  at (4, 0.6)  {};

	    \draw[edgeJ] (a)  -- (b);  
	    \draw[edgeI] (a2) -- (b);  
	\end{tikzpicture}
        \caption{}
        \label{fig:degree-to-self-representative-after}
    \end{subfigure}
    \caption{The exchange in the proof of Claim~\ref{claim:degree-to-self-representative}:
    \(ab\) is added to \(R_j\), \(a'b\) is added to \(R_i\), and \(a\) and \(b\) swap sets.
    \subref{fig:degree-to-self-representative-before} illustrates \(L_i\) and \(L_j\) in \(\calS\);
    \subref{fig:degree-to-self-representative-after} illustrates \(L_i\) and \(L_j\) in \(\calS'\).}
    \label{fig:degree-to-self-representative}
\end{figure}
The next claim follows from the minimality of \(\e(\calS)\).
Observe that, due to the order of the parameters being lexicographical, 
in order to invoke the minimality of \(\e(\calS)\),
we must not increase its number of self-representatives.

\begin{claim}\label{claim:R_i-minimality}
  Let \(i\in [k]\).
  Then \(R_i+x_iy_i\) is acyclic and
  each component of \(R_i\) joins a vertex of \(V_i\) to at least one formal representative of \(V_i\).
  More precisely, we have \(R_i = \cup_{a\in L_i\setminus V_i}P_a\),
  where \(P_a\) is the unique path in \(R_i\) that joins \(a\) to a vertex of \(V_i\).
  In particular, each component of \(R_i\) contains precisely one vertex of \(V_i\).
\end{claim}

\begin{proof}
  If \(R_i+x_iy_i\) contains a cycle \(C\), 
  then the removal (from \(R_i\)) of any edge of \(C\)
  yields a representative system \(\calS'\) for which \(\ar(\calS') = \ar(\calS)\) and \(\e(\calS') \leq \e(\calS) - 1\), a contradiction to the choice of \(\calS\).
  Analogously, if there is a component \(R_i^1\) of \(R_i\) that does not contain a formal representative,
  the removal of \(E(R_i^1)\) (and the resulting isolated vertices) yields a representative system as above.
  Moreover, for each \(a\in L_i\setminus V_i\) (if any), let \(P_a\) be the (unique) path in \(R_i\) 
  that joins \(a\) to a vertex of \(V_i\), and let \(R_i^- = \cup_{a\in L_i\setminus V_i}P_a\).
  If there is an edge in \(R_i\) that is not in \(R_i^-\),
  then its removal yields a representative system as above.
\end{proof}

In what follows, given a tree \(T\) and two vertices \(u, v\in V(T)\),
we denote by \(T[u,v]\) the (unique) subpath of \(T\)
that joins \(u\) and \(v\).
If \(v\in V(R_i)\), we denote by \(R_i[v]\) the unique path in \(R_i\) that joins \(V_i\) to \(v\);
in the case \(v\in V_i\setminus V(R_i)\), \(R_i[v]\) denotes the trivial path consisting only of \(v\).
Moreover, given \(i\in [k]\) and \(a\in V_i \cup V(R_i)\),
if \(a\in V(R_i)\), then we denote by \(R_i^a\) the component of \(R_i\) that contains \(a\);
and if \(a\in V_i\setminus V(R_i)\), then we denote by \(R_i^a\) the trivial graph consisting solely of \(a\).

\begin{claim}\label{claim:edge-representative-to-R_i-new}
    Let \(i\in [k]\) and \(x,y\in V_i\cup V(R_i)\).
    If \(xy \in E^*(\mathcal{S})\), then \(R_i^x \neq R_i^y\).
\end{claim}

\begin{proof}
  Suppose that \(y\in V(R_i^x)\) and let \(Q = R_i^x[x,y]\).
  Note that \(Q + xy\) is a cycle, and hence \(Q\) has length at least \(3\).
  Let \(L_i = \{a,a'\}\) and let \(P_a = R_i[a]\) and \(P_{a'} = R_i[a']\).
  If \(E(P_{a})\cap E(Q) = \emptyset\) or \(E(Q) \subseteq E(P_{a})\),
  and \(E(P_{a'})\cap E(Q) = \emptyset\) or \(E(Q) \subseteq E(P_{a'})\),
  then replacing \(Q\) by \(xy\) yields a representative system with 
  a smaller number of total edges, a contradiction.
  Therefore, we may assume that \(P_a\) or \(P_{a'}\), say \(P_a\), has some, but not all, edges of \(Q\).
  Now, by Claim~\ref{claim:R_i-minimality}, we have \(R_i = P_a \cup P_{a'}\),
  and hence \(E(Q)\setminus E(P_a) \subseteq E(P_{a'})\).
  In particular, \(a\) and \(a'\) are in the same (unique) component of \(R_i\).
  Let \(w\) be the vertex in \(V(P_{a})\cap V(Q)\) that is closest to \(a'\) along \(P_{a'}\).
  Then, there is \(X\in \{Q[x,w],Q[w,y]\}\) with length at least \(2\),
  and replacing \(X\) by \(xy\) yields a representative system as above, 
  a contradiction (see Figure~\ref{fig:edge-representative-to-Ri}).
\end{proof}

\begin{figure}
    \centering
    \begin{subfigure}[b]{0.48\textwidth}
        \centering
	\begin{tikzpicture}[
	    every node/.style={font=\small},
	    colorI/.style={draw={rgb,255:red,213;green,94;blue,0}, line cap=round, dash pattern=on 0pt off 3.5pt},
	    colorJ/.style={draw={rgb,255:red,0;green,114;blue,178}, dash pattern=on 6pt off 3pt},
	    edgeI/.style={colorI, line width=2.2pt},
	    edgeJ/.style={colorJ, line width=1.6pt},
	    edgeStar/.style={black, line width=1.2pt},
	    wavy/.style={decorate, decoration={snake, amplitude=1.1mm, segment length=9mm, pre length=2mm, post length=2mm}},
	    pathI/.style={edgeI, wavy},
	    pathJ/.style={edgeJ, wavy},
	    pathStar/.style={edgeStar, wavy},
	    setI/.style={colorI, line width=1.8pt},
	    setJ/.style={colorJ, line width=1.4pt},
	    labelI/.style={text={rgb,255:red,213;green,94;blue,0}},
	    labelJ/.style={text={rgb,255:red,0;green,114;blue,178}},
	    selfrep/.style={rectangle, fill=black, inner sep=0pt, minimum size=6.5pt}, 
	    formalrep/.style={diamond, fill=black, inner sep=0pt, minimum size=9pt},     
	    unknown/.style={circle, fill=black, inner sep=0pt, minimum size=6pt},       
	]
	    \draw[setI] (5,0) ellipse (0.8cm and 1.5cm);
	    \node[labelI] at (5,-1.9) {$L_i$};
	    \draw[setI] (0,0) ellipse (0.6cm and 1cm);
	    \node[labelI] at (0,-1.4) {$V_i$};

	    \node[unknown, label=right:{$a$}]   (a)  at (5, 0.6)   {};
	    \node[unknown, label=right:{$a'$}]  (a2) at (5,-0.6)   {};
	    \node[unknown, label=below:{$y$}]  (b)  at (1, 0.6) {};
	    \node[unknown]                     (v)  at (0,.4) {};
	    \node[unknown]                     (xx)  at (3, 0.3) {};
	    \node[unknown, label=above:{$x$}]  (x)  at (4, 1.2) {};
	    \node[unknown, label=above:{$w$}]  (w)  at (2, 0) {};

	    \draw[pathI] (v) to[out=0, in=135] (b);
	    \draw[pathI] (b) to[out=30, in=190] (w);
	    \draw[pathI] (w) to[out=255, in=200] (a2);

	    \draw[pathI] (x) -- (xx);
	    \draw[pathI] (a) -- (x);
	    \draw[pathI] (xx) -- (w);
	    \draw[edgeStar] (x) to [bend right] (b);
	\end{tikzpicture}
        \caption{}
        \label{fig:edge-representative-to-Ri-before.}
    \end{subfigure}
    \hfill
    \begin{subfigure}[b]{0.48\textwidth}
        \centering
	\begin{tikzpicture}[
	    every node/.style={font=\small},
	    colorI/.style={draw={rgb,255:red,213;green,94;blue,0}, line cap=round, dash pattern=on 0pt off 3.5pt},
	    colorJ/.style={draw={rgb,255:red,0;green,114;blue,178}, dash pattern=on 6pt off 3pt},
	    edgeI/.style={colorI, line width=2.2pt},
	    edgeJ/.style={colorJ, line width=1.6pt},
	    edgeStar/.style={black, line width=1.2pt},
	    wavy/.style={decorate, decoration={snake, amplitude=1.1mm, segment length=9mm, pre length=2mm, post length=2mm}},
	    pathI/.style={edgeI, wavy},
	    pathJ/.style={edgeJ, wavy},
	    pathStar/.style={edgeStar, wavy},
	    setI/.style={colorI, line width=1.8pt},
	    setJ/.style={colorJ, line width=1.4pt},
	    labelI/.style={text={rgb,255:red,213;green,94;blue,0}},
	    labelJ/.style={text={rgb,255:red,0;green,114;blue,178}},
	    selfrep/.style={rectangle, fill=black, inner sep=0pt, minimum size=6.5pt}, 
	    formalrep/.style={diamond, fill=black, inner sep=0pt, minimum size=9pt},     
	    unknown/.style={circle, fill=black, inner sep=0pt, minimum size=6pt},       
	]
	    \draw[setI] (5,0) ellipse (0.8cm and 1.5cm);
	    \node[labelI] at (5,-1.9) {$L_i$};
	    \draw[setI] (0,0) ellipse (0.6cm and 1cm);
	    \node[labelI] at (0,-1.4) {$V_i$};

	    \node[unknown, label=right:{$a$}]   (a)  at (5, 0.6)   {};
	    \node[unknown, label=right:{$a'$}]  (a2) at (5,-0.6)   {};
	    \node[unknown, label=below:{$y$}]  (b)  at (1, 0.6) {};
	    \node[unknown]                     (v)  at (0,.4) {};
	    \node[unknown]                     (xx)  at (3, 0.3) {};
	    \node[unknown, label=above:{$x$}]  (x)  at (4, 1.2) {};
	    \node[unknown, label=above:{$w$}]  (w)  at (2, 0) {};

	    \draw[pathI] (v) to[out=0, in=135] (b);
	    \draw[pathI] (b) to[out=30, in=190] (w);
	    \draw[pathI] (w) to[out=255, in=200] (a2);

	    \draw[pathStar] (x) -- (xx);
	    \draw[pathI] (a) -- (x);
	    \draw[pathStar] (xx) -- (w);
	    \draw[edgeI] (x) to [bend right] (b);
	\end{tikzpicture}
        \caption{}
        \label{fig:edge-representative-to-Ri-after}
    \end{subfigure}
    \caption{The exchange in the proof of Claim~\ref{claim:edge-representative-to-R_i-new}
    in the case \(X = Q[x,w]\): the path \(X\) is removed from \(R_i\) and replaced by \(xy\).
    The case \(X = Q[w,y]\) is analogous.}
    \label{fig:edge-representative-to-Ri}
\end{figure}
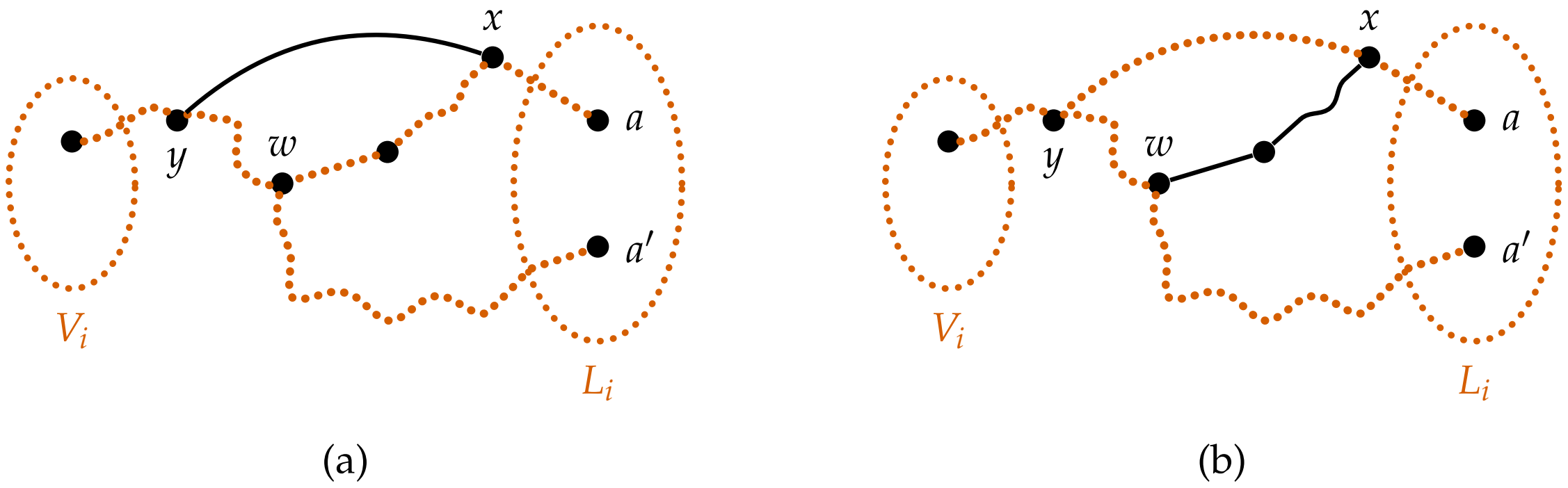

\begin{claim}\label{claim:edge-on-self-representative}
    Let \(i\in [k]\) and \(x\in V_i\).
    If \(xy\in E^*(\mathcal{S})\) for \(y\in V_i\cup V(R_i)\),
    then \(R_i[y] = vwy\), 
    where \(v\in V_i\setminus\{x\}\), 
    and \(L_i = \{a,a'\}\) with \(R_i[y]\subseteq R_i[a]\),
    and \(w\) is the last vertex of \(R_i[a']\) in \(R_i[y]\) when starting \(R_i[a']\) at \(V_i\). 
    In particular, \(x\) is a formal representative.
\end{claim}

\begin{proof}
  Since \(V_i\) is an independent set of \(H\) and \(x\in V_i\), we have \(y\notin V_i\).
    Thus we may assume that \(y\in V(R_i)\setminus V_i\).
    By Claim~\ref{claim:edge-representative-to-R_i-new}, \(R_i^x\neq R_i^y\).
    Since \(y\notin V_i\), \(P_y = R_i[y]\) is a non-empty path starting in a vertex  \(v\in V_i\setminus\{x\}\),
    which implies that \(xy + xv + R_i[y]\) is a cycle in \(G\),
    and hence, since \(G\) is triangle-free, \(R_i[y]\) has length at least \(2\).
    Now, let \(L_i = \{a,a'\}\) and let \(Q_a = R_i[a]\) and \(Q_{a'} = R_i[a']\).
    We may assume, without loss of generality, that \(P_y \subseteq Q_a\).
    If \(E(Q_{a'})\cap E(P_y) = \emptyset\) or \(P_y \subseteq Q_{a'}\),
    then replacing \(P_y\) by \(xy\) yields a representative system with a smaller total number of edges.
    Therefore, \(Q_{a'}\) contains some, but not all, edges of \(P_y\).
    In particular, \(L_i \subseteq R_i^y\), and hence \(x\in V_i\setminus L_i\) and \(x\) is a formal representative.
    Let \(w\) be the last vertex of \(Q_{a'}\) in \(P_y\),
    when starting \(Q_{a'}\) at \(V_i\).
    Now, if \(P_y\) has length at least \(3\),
    then there is \(X \in \{R_i[w],R_i[w,y]\}\) with length at least \(2\),
    and replacing \(X\) by \(xy\) yields a representative system with a smaller total number of edges.
    Therefore, \(P_y\) has length \(2\), and hence \(P_y\) is as desired.
\end{proof}

A straightforward consequence of Claim~\ref{claim:edge-on-self-representative} is the following.

\begin{claim}\label{claim:no-edge-on-self-representative}
  Let \(i\in[k]\) and \(x\in L_i\).
   If \(xy\in E^*(\mathcal{S})\) for \(y\in V_i\cup V(R_i)\), then \(x\) is a formal representative.
\end{claim}

\begin{claim}\label{claim:edge-to-Ri}
  Let \(i\in [k]\). Let \(a \in L_i\) and let \(ab\in E^*(\calS)\) with \(b\in V(R_i)\setminus V_i\).
  Then \(R_i[b]\) consists of a trapped edge. 
  In particular, \(L_i = \{a,b\}\). 
\end{claim}

\begin{proof}
  By Claim~\ref{claim:edge-representative-to-R_i-new} we may assume that \(R_i^a \neq R_i^b\).
  Consider the representative system \(\calS'\) obtained from \(\calS\)
  by replacing \(R_i^b[b]\) by \(ab\) in \(R_i\).
  Observe that \(\ar(\calS') = \ar(\calS)\)
  and \(\totalcomp(\calS') = \totalcomp(\calS) - 1\).
  Moreover, since \(b\notin V_i\), \(R_i^b[b]\) has at least one edge, and hence \(\e(\calS') \leq \e(\calS)\). 
  By the minimality of \(\e(\calS)\), 
  we conclude that \(R_i^b[b]\) consists of a single edge \(vb\) for some \(v\in V_i\).
  If \(vb\) is not a trapped edge,
  then \(\totaltrapped(\calS') \geq \totaltrapped(\calS)\), 
  which yields a contradiction to the minimality of \(\totalcomp(\calS)\).
  Therefore, \(vb\) is a trapped edge, as desired.
  Hence, since $b \notin V_i$ and \(vb\) is a trapped edge, 
  we have $b \in L_i$ and \(L_i = \{a,b\}\).
\end{proof}

Applying Claim~\ref{claim:edge-to-Ri} twice gives us the following.

\begin{claim}\label{claim:structure-of-uncolored-edge-joining-representatives}
  Let \(i\in [k]\) and suppose that \(a\) and \(a'\) are two formal representatives of \(V_i\),
  and that  \(aa'\in E^*(\calS)\).
  Then \(R_i\) has precisely two components, each of which is a trapped edge.
\end{claim}

We next strengthen this conclusion as follows.

\begin{claim}\label{claim:strong-structure-of-uncolored-edge-joining-representatives}
  Let \(i\in [k]\) and suppose that \(a\) and \(a'\) are two formal representatives of \(V_i\),
  and that  \(aa'\in E^*(\calS)\).
  Let \(j\in [k]\) be such that \(a\in V_j\).
  Then \(a'\notin V_j\cup V(R_j)\).
\end{claim}

\begin{proof}
Suppose that \(a'\in V_j \cup V(R_j)\).
By Claim~\ref{claim:structure-of-uncolored-edge-joining-representatives},
\(R_i\) consists of two components, each of which is a trapped edge,
say \(E(R_i) = \{ua,u'a'\}\) with \(V_i = \{u,u'\}\).
Now, since \(a\in V_j\) and \(aa'\in E^*(\calS)\),
by Claim~\ref{claim:edge-on-self-representative},
we have \(P_{a'} = R_j[a'] = vwa'\),
where \(v\in V_j\setminus\{a\}\),
and \(L_j = \{b,b'\}\) with \(P_{a'}\subseteq R_j[b]\),
and \(w\) is the last vertex of \(R_j[b']\) in \(P_{a'}\)
when starting \(R_j[b']\) at \(V_j\).
Since \(ua\) is a trapped edge and \(a\in V_j\), we have \(u\in L_j\).
If \(u = b\), then
replacing \(ua\) by \(aa'\) in \(R_i\), and \(R_j[w,b]\) by \(ua\) in \(R_j\) yields a representative system with a smaller total number of edges
because \(R_j[w,b]\) has length at least \(2\) (see Figure~\ref{fig:strong-structure1}).
\begin{figure}[h]
    \centering
    \begin{subfigure}[b]{0.48\textwidth}
        \centering
	\begin{tikzpicture}[
	    scale=0.75,
	    every node/.style={font=\small},
	    colorI/.style={draw={rgb,255:red,213;green,94;blue,0}, line cap=round, dash pattern=on 0pt off 3.5pt},
	    colorJ/.style={draw={rgb,255:red,0;green,114;blue,178}, dash pattern=on 6pt off 3pt},
	    edgeI/.style={colorI, line width=2.2pt},
	    edgeJ/.style={colorJ, line width=1.6pt},
	    edgeStar/.style={black, line width=1.2pt},
	    wavy/.style={decorate, decoration={snake, amplitude=1.1mm, segment length=9mm, pre length=2mm, post length=2mm}},
	    pathI/.style={edgeI, wavy},
	    pathJ/.style={edgeJ, wavy},
	    pathStar/.style={edgeStar, wavy},
	    setI/.style={colorI, line width=1.8pt},
	    setJ/.style={colorJ, line width=1.4pt},
	    labelI/.style={text={rgb,255:red,213;green,94;blue,0}},
	    labelJ/.style={text={rgb,255:red,0;green,114;blue,178}},
	    selfrep/.style={rectangle, fill=black, inner sep=0pt, minimum size=6.5pt}, 
	    formalrep/.style={diamond, fill=black, inner sep=0pt, minimum size=9pt},     
	    unknown/.style={circle, fill=black, inner sep=0pt, minimum size=6pt},       
	]
	    \draw[setI] (5,0) ellipse (1.0cm and 1.7cm);
	    \node[labelI] at (5,-2.05) {$L_i$};
	    \draw[setJ] (5,1.7) ellipse (0.85cm and 1.35cm);
	    \node[labelJ] at (5.8,3.0) {$V_j$};
	    \draw[setI] (0,0) ellipse (1.0cm and 1.7cm);
	    \node[labelI] at (0,-2.05) {$V_i$};
	    \draw[setJ] (0,1.7) ellipse (0.85cm and 1.35cm);
	    \node[labelJ] at (-.7,3.1) {$L_j$};

	    \node[formalrep, label=above:{$a$}]              (a)  at (5, 0.6)    {};
	    \node[formalrep, label=right:{$a'$}]              (a2) at (5,-0.6)    {};
	    \node[unknown,   label=left:{$v$}]              (v)  at (5, 2.4)    {};
	    \node[unknown,   label=right:{$w$}]               (w)  at (6.8, 0.9) {};
	    \node[formalrep, label=below:{$u=b$}]      (u)  at (0, 0.6)    {};
	    \node[unknown,   label=below:{$u'$}]             (u2) at (0,-0.6)    {};
	    \node[unknown,   label=below:{$b'$}]          (bt) at (0, 2.65)    {};

	    \draw[edgeI] (a) -- (u);
	    \draw[edgeI] (a2) -- (u2);
	    \draw[edgeStar] (a) -- (a2);
	    \draw[edgeJ] (v) -- (w);
	    \draw[edgeJ] (w) -- (a2);
	    \draw[pathJ] (w) to[out=80, in=0] (5.9,3.4) -- (2,3.4) to[out=180, in=45] (bt);
	    \draw[pathJ] (a2) to[out=-120, in=0] (3.4,-2.4) -- (0,-2.4) to[out=180, in=-90] (-1.5,-0.9) to[out=90, in=-170] (u);
	\end{tikzpicture}
        \caption{}
        \label{fig:strong-structure-u-eq-b-before}
    \end{subfigure}
    \hfill
    \begin{subfigure}[b]{0.48\textwidth}
        \centering
	\begin{tikzpicture}[
	    scale=0.75,
	    every node/.style={font=\small},
	    colorI/.style={draw={rgb,255:red,213;green,94;blue,0}, line cap=round, dash pattern=on 0pt off 3.5pt},
	    colorJ/.style={draw={rgb,255:red,0;green,114;blue,178}, dash pattern=on 6pt off 3pt},
	    edgeI/.style={colorI, line width=2.2pt},
	    edgeJ/.style={colorJ, line width=1.6pt},
	    edgeStar/.style={black, line width=1.2pt},
	    wavy/.style={decorate, decoration={snake, amplitude=1.1mm, segment length=9mm, pre length=2mm, post length=2mm}},
	    pathI/.style={edgeI, wavy},
	    pathJ/.style={edgeJ, wavy},
	    pathStar/.style={edgeStar, wavy},
	    setI/.style={colorI, line width=1.8pt},
	    setJ/.style={colorJ, line width=1.4pt},
	    labelI/.style={text={rgb,255:red,213;green,94;blue,0}},
	    labelJ/.style={text={rgb,255:red,0;green,114;blue,178}},
	    selfrep/.style={rectangle, fill=black, inner sep=0pt, minimum size=6.5pt}, 
	    formalrep/.style={diamond, fill=black, inner sep=0pt, minimum size=9pt},     
	    unknown/.style={circle, fill=black, inner sep=0pt, minimum size=6pt},       
	]
	    \draw[setI] (5,0) ellipse (1.0cm and 1.7cm);
	    \node[labelI] at (5,-2.05) {$L_i$};
	    \draw[setJ] (5,1.7) ellipse (0.85cm and 1.35cm);
	    \node[labelJ] at (5.8,3.0) {$V_j$};
	    \draw[setI] (0,0) ellipse (1.0cm and 1.7cm);
	    \node[labelI] at (0,-2.05) {$V_i$};
	    \draw[setJ] (0,1.7) ellipse (0.85cm and 1.35cm);
	    \node[labelJ] at (-.7,3.1) {$L_j$};

	    \node[formalrep, label=above:{$a$}]              (a)  at (5, 0.6)    {};
	    \node[formalrep, label=right:{$a'$}]              (a2) at (5,-0.6)    {};
	    \node[unknown,   label=left:{$v$}]              (v)  at (5, 2.4)    {};
	    \node[unknown,   label=right:{$w$}]               (w)  at (6.8, 0.9) {};
	    \node[formalrep, label=below:{$u=b$}]      (u)  at (0, 0.6)    {};
	    \node[unknown,   label=below:{$u'$}]             (u2) at (0,-0.6)    {};
	    \node[unknown,   label=below:{$b'$}]          (bt) at (0, 2.65)    {};

	    \draw[edgeJ] (a) -- (u);
	    \draw[edgeI] (a2) -- (u2);
	    \draw[edgeI] (a) -- (a2);
	    \draw[edgeJ] (v) -- (w);
	    \draw[edgeStar] (w) -- (a2);
	    \draw[pathJ] (w) to[out=80, in=0] (5.9,3.4) -- (2,3.4) to[out=180, in=45] (bt);
	    \draw[pathStar] (a2) to[out=-120, in=0] (3.4,-2.4) -- (0,-2.4) to[out=180, in=-90] (-1.5,-0.9) to[out=90, in=-170] (u);
	\end{tikzpicture}
        \caption{}
        \label{fig:strong-structure-u-eq-b-after}
    \end{subfigure}
        \caption{The exchange in the proof of 
    Claim~\ref{claim:strong-structure-of-uncolored-edge-joining-representatives} in the case \(u = b\):
    \(aa'\) replaces \(ua\) in \(R_i\), and \(ua\) replaces \(R_j[w,b]\) in \(R_j\).}
    \label{fig:strong-structure1}
\end{figure}
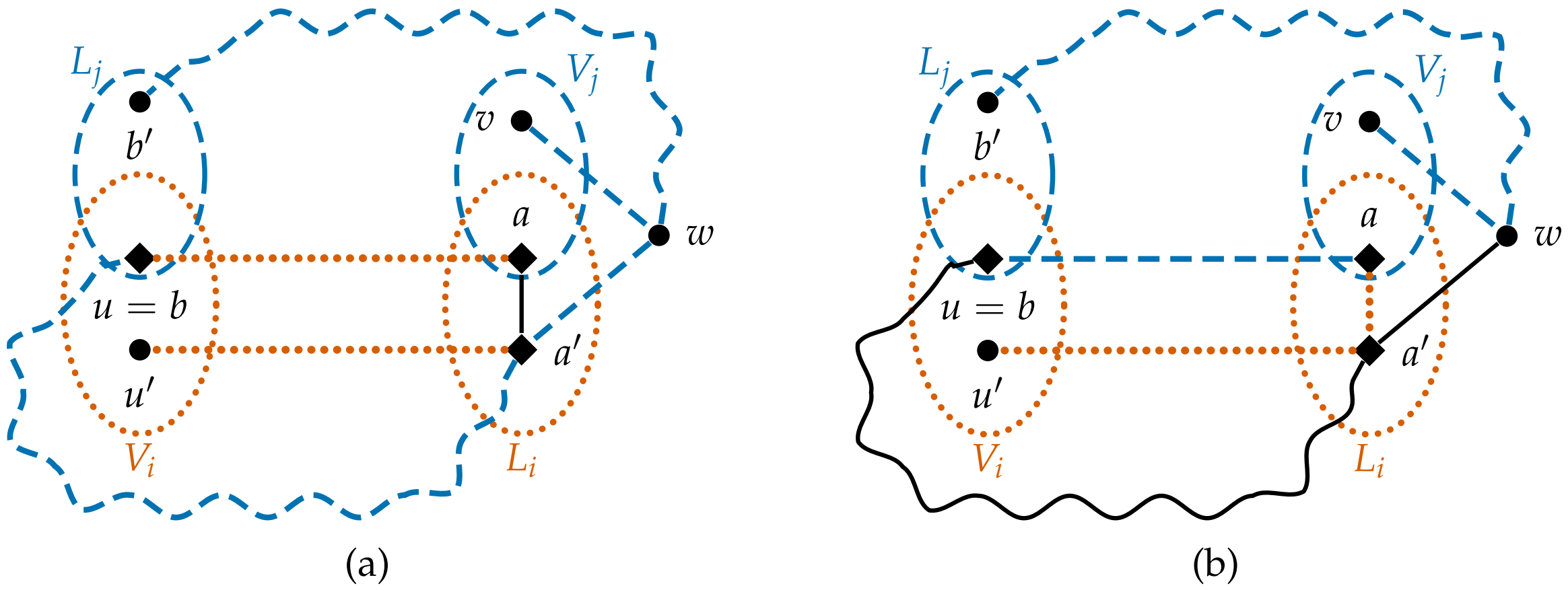
Thus, we may assume that \(u = b'\).
Note that if \(vw\) is a trapped edge, then \(w\in L_j\). 
In particular, since \(w\neq b\), we have \(w = b' = u\).
But in this case \(wa'aw\) induces a triangle in \(G\).
Thus, \(vw\) is not a trapped edge.
Now, consider the representative system \(\calS'\) obtained from \(\calS\)
by replacing \(ua\) by \(aa'\) in \(R_i\), and \(vw\) by \(ua\) in \(R_j\) (see Figure~\ref{fig:strong-structure2}).
\begin{figure}[h]
    \begin{subfigure}[b]{0.48\textwidth}
        \centering
	\begin{tikzpicture}[
	    scale=0.75,
	    every node/.style={font=\small},
	    colorI/.style={draw={rgb,255:red,213;green,94;blue,0}, line cap=round, dash pattern=on 0pt off 3.5pt},
	    colorJ/.style={draw={rgb,255:red,0;green,114;blue,178}, dash pattern=on 6pt off 3pt},
	    edgeI/.style={colorI, line width=2.2pt},
	    edgeJ/.style={colorJ, line width=1.6pt},
	    edgeStar/.style={black, line width=1.2pt},
	    wavy/.style={decorate, decoration={snake, amplitude=1.1mm, segment length=9mm, pre length=2mm, post length=2mm}},
	    pathI/.style={edgeI, wavy},
	    pathJ/.style={edgeJ, wavy},
	    pathStar/.style={edgeStar, wavy},
	    setI/.style={colorI, line width=1.8pt},
	    setJ/.style={colorJ, line width=1.4pt},
	    labelI/.style={text={rgb,255:red,213;green,94;blue,0}},
	    labelJ/.style={text={rgb,255:red,0;green,114;blue,178}},
	    selfrep/.style={rectangle, fill=black, inner sep=0pt, minimum size=6.5pt}, 
	    formalrep/.style={diamond, fill=black, inner sep=0pt, minimum size=9pt},     
	    unknown/.style={circle, fill=black, inner sep=0pt, minimum size=6pt},       
	]
	    \draw[setI] (5,0) ellipse (1.0cm and 1.7cm);
	    \node[labelI] at (5,-2.05) {$L_i$};
	    \draw[setJ] (5,1.7) ellipse (0.85cm and 1.35cm);
	    \node[labelJ] at (5.8,3.0) {$V_j$};
	    \draw[setI] (0,0) ellipse (1.0cm and 1.7cm);
	    \node[labelI] at (0,-2.05) {$V_i$};
	    \draw[setJ] (0,1.7) ellipse (0.85cm and 1.35cm);
	    \node[labelJ] at (-.7,3.1) {$L_j$};

	    \node[formalrep, label=above:{$a$}]              (a)  at (5, 0.6)    {};
	    \node[formalrep, label=right:{$a'$}]              (a2) at (5,-0.6)    {};
	    \node[unknown,   label=left:{$v$}]              (v)  at (5, 2.4)    {};
	    \node[unknown,   label=right:{$w$}]               (w)  at (6.8, 0.9) {};
	    \node[formalrep, label=below:{$u=b$}]      (u)  at (0, 0.6)    {};
	    \node[unknown,   label=below:{$u'$}]             (u2) at (0,-0.6)    {};
	    \node[unknown,   label=below:{$b'$}]          (bt) at (0, 2.65)    {};

	    \draw[edgeI] (a) -- (u);
	    \draw[edgeI] (a2) -- (u2);
	    \draw[edgeStar] (a) -- (a2);
	    \draw[edgeJ] (v) -- (w);
	    \draw[edgeJ] (w) -- (a2);
	    \draw[pathJ] (w) to[out=80, in=0] (5.9,3.4) -- (3.8,3.4) to[out=180, in=80] (2.6,1.9) to[out=-100, in=10] (u);
	    \draw[pathJ] (a2) to[out=-120, in=0] (3.4,-2.4) -- (0,-2.4) to[out=180, in=-90] (-1.5,-0.9) -- (-1.5,1.9) to[out=90, in=180] (bt);
	\end{tikzpicture}
        \caption{}
        \label{fig:strong-structure-u-eq-bp-before}
    \end{subfigure}
    \hfill
    \begin{subfigure}[b]{0.48\textwidth}
        \centering
	\begin{tikzpicture}[
	    scale=0.75,
	    every node/.style={font=\small},
	    colorI/.style={draw={rgb,255:red,213;green,94;blue,0}, line cap=round, dash pattern=on 0pt off 3.5pt},
	    colorJ/.style={draw={rgb,255:red,0;green,114;blue,178}, dash pattern=on 6pt off 3pt},
	    edgeI/.style={colorI, line width=2.2pt},
	    edgeJ/.style={colorJ, line width=1.6pt},
	    edgeStar/.style={black, line width=1.2pt},
	    wavy/.style={decorate, decoration={snake, amplitude=1.1mm, segment length=9mm, pre length=2mm, post length=2mm}},
	    pathI/.style={edgeI, wavy},
	    pathJ/.style={edgeJ, wavy},
	    pathStar/.style={edgeStar, wavy},
	    setI/.style={colorI, line width=1.8pt},
	    setJ/.style={colorJ, line width=1.4pt},
	    labelI/.style={text={rgb,255:red,213;green,94;blue,0}},
	    labelJ/.style={text={rgb,255:red,0;green,114;blue,178}},
	    selfrep/.style={rectangle, fill=black, inner sep=0pt, minimum size=6.5pt}, 
	    formalrep/.style={diamond, fill=black, inner sep=0pt, minimum size=9pt},     
	    unknown/.style={circle, fill=black, inner sep=0pt, minimum size=6pt},       
	]
	    \draw[setI] (5,0) ellipse (1.0cm and 1.7cm);
	    \node[labelI] at (5,-2.05) {$L_i$};
	    \draw[setJ] (5,1.7) ellipse (0.85cm and 1.35cm);
	    \node[labelJ] at (5.8,3.0) {$V_j$};
	    \draw[setI] (0,0) ellipse (1.0cm and 1.7cm);
	    \node[labelI] at (0,-2.05) {$V_i$};
	    \draw[setJ] (0,1.7) ellipse (0.85cm and 1.35cm);
	    \node[labelJ] at (-.7,3.1) {$L_j$};

	    \node[formalrep, label=above:{$a$}]              (a)  at (5, 0.6)    {};
	    \node[formalrep, label=right:{$a'$}]              (a2) at (5,-0.6)    {};
	    \node[unknown,   label=left:{$v$}]              (v)  at (5, 2.4)    {};
	    \node[unknown,   label=right:{$w$}]               (w)  at (6.8, 0.9) {};
	    \node[formalrep, label=below:{$u=b$}]      (u)  at (0, 0.6)    {};
	    \node[unknown,   label=below:{$u'$}]             (u2) at (0,-0.6)    {};
	    \node[unknown,   label=below:{$b'$}]          (bt) at (0, 2.65)    {};

	    \draw[edgeJ] (a) -- (u);
	    \draw[edgeI] (a2) -- (u2);
	    \draw[edgeI] (a) -- (a2);
	    \draw[edgeStar] (v) -- (w);
	    \draw[edgeJ] (w) -- (a2);
	    \draw[pathJ] (w) to[out=80, in=0] (5.9,3.4) -- (3.8,3.4) to[out=180, in=80] (2.6,1.9) to[out=-100, in=10] (u);
	    \draw[pathJ] (a2) to[out=-120, in=0] (3.4,-2.4) -- (0,-2.4) to[out=180, in=-90] (-1.5,-0.9) -- (-1.5,1.9) to[out=90, in=180] (bt);
	\end{tikzpicture}
        \caption{}
        \label{fig:strong-structure-u-eq-bp-after}
    \end{subfigure}
    \caption{The exchange in the proof of 
    Claim~\ref{claim:strong-structure-of-uncolored-edge-joining-representatives} in the case \(u = b'\):
    \(aa'\) replaces \(ua\) in \(R_i\),
    and \(ua\) replaces \(vw\) in \(R_j\).}
    \label{fig:strong-structure2}
\end{figure}
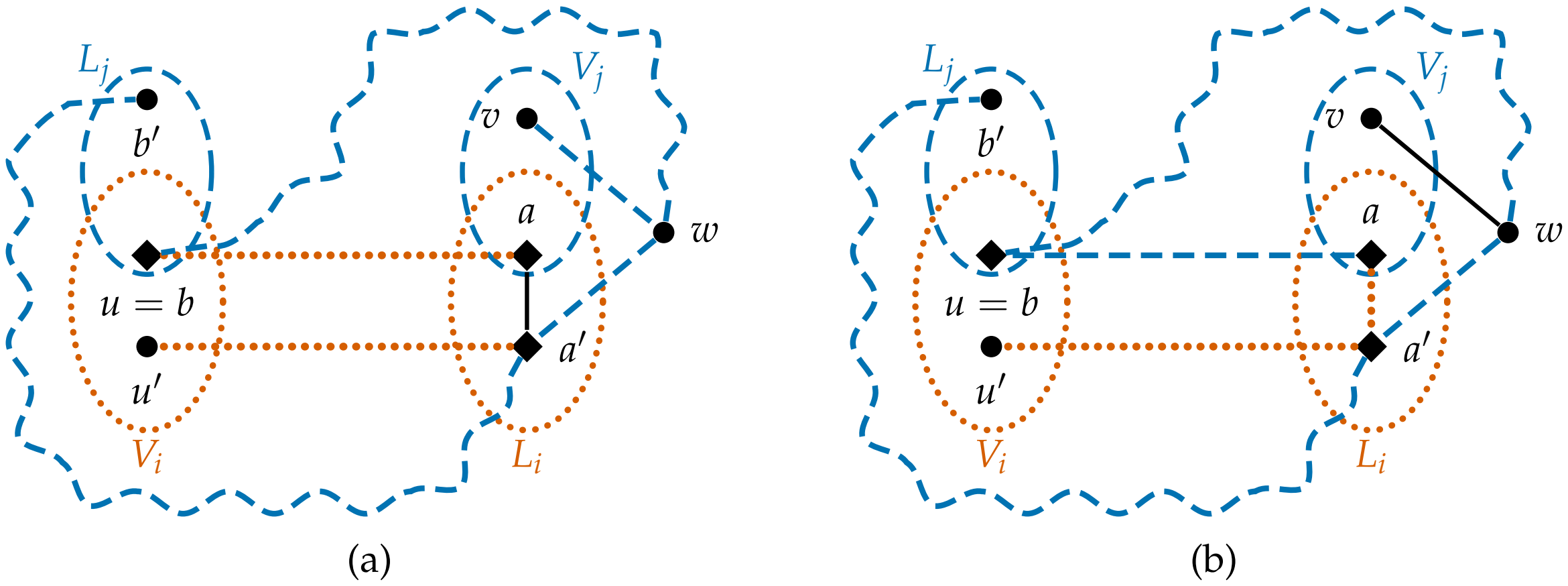
We have \(\ar(\calS') = \ar(\calS)\), \(\e(\calS') = \e(\calS)\), \(\totaltrapped(\calS') \geq \totaltrapped(\calS)\).
But then
\(R_i\) and \(R_j\) have, respectively, two and one components in \(\calS\),
while \(R_i\) and \(R_j\) have both one component in \(\calS'\),
and hence \(\totalcomp(\calS') \leq \totalcomp(\calS) - 1\),
a contradiction.
\end{proof}

Let \(\TT\) be the set of trapped edges in \(G\), with respect to \(\calS\).

\begin{claim}\label{claim:no-uncolored-trapped}
  \(\TT \subseteq \bigcup_{i=1}^k E(R_i)\).
  Equivalently, \(\TT \cap E^*(\calS) = \emptyset\).
\end{claim}

\begin{proof}
  Let \(ab\in E^*(\calS)\) be a trapped edge,
  and let \(i,j\in [k]\) be such that \(a\in V_j\cap L_i\) and \(b\in V_i\cap L_j\).
  Let \(P = R_i[a]\).
  If there is a non-trapped edge \(e\) in \(P\),
  then replacing \(e\) by \(ab\) yields a representative system 
  with more trapped edges, a contradiction.
  Thus, we may assume that \(P\) contains only trapped edges.
  Now, let \(ua\) be the edge in \(P\) incident to \(a\).
  Since \(ua\) is a trapped edge and \(a\in L_i\), we have \(u\in V_i\).
  Therefore, we have \(P = ua\).
  Now, since both \(ua\) and \(ab\) are trapped edges,
  and \(a\in V_j\cap L_i\), we have \(u,b \in V_i\cap L_j\).
  In particular, \(L_j = V_i = \{u,b\}\),
  but then \(auba\) induces a triangle in \(G\),
  a contradiction.
\end{proof}

\begin{claim}\label{claim:edge-formal-to-root-new}
    Let \(i\in [k]\) and \(L_i = \{a,a'\}\).
    Suppose that \(a\) is a formal representative of \(V_i\)
    and \(ab\in E^*(\mathcal{S})\) with \(b\in V_i\).
    Then 
    (1) \(a'\) and \(b\) are formal representatives; and
    (2) \(R_i = va'a\) for \(v\in V_i\setminus\{b\}\).
    Moreover, let \(j\) be such that \(b\in L_j\).
    Then (3) \(a\notin V_j\cup V(R_j)\).
\end{claim}

\begin{proof}
Let \(P_a = R_i[a]\) and \(P_{a'} = R_i[a']\).
By Claim~\ref{claim:edge-on-self-representative}, we have \(P_a = vwa\),
where \(v\in V_i\setminus\{b\}\) and \(w\) is the last vertex of \(P_{a'}\) in \(R_i[a]\)
when starting \(P_{a'}\) at \(V_i\),
and \(b\) is a formal representative.
Now, if \(w\neq a'\), then \(vw\) is not a trapped edge and \(\Delta(R_i) = 3\).
In this case, replacing \(R_i[w]\) by \(ab\) yields a representative system \(\calS'\)
for which we have \(\ar(\calS') = \ar(\calS)\), \(\e(\calS') = \e(\calS)\), 
\(\totaltrapped(\calS') \geq \totaltrapped(\calS)\), \(\totalcomp(\calS') = \totalcomp(\calS)\), 
but \(\totaldelta(\calS') \leq \totaldelta(\calS)-1\),
a contradiction.
We conclude that \(R_i = P_a = va'a\).
This proves (2).
In particular, \(a'\) is a formal representative (of \(V_i\)).
This proves (1).
Now, let \(j\) be such that \(b\in L_j\).
Since \(L_i = \{a,a'\}\), we have \(j\neq i\).
Suppose \(a\in V_j\cup V(R_j)\).
If \(a\in V_j\), then \(ab\) is a trapped edge in \(E^*(\calS)\),
a contradiction to Claim~\ref{claim:no-uncolored-trapped}.
Now, suppose that \(a\in V(R_j)\).
By Claim~\ref{claim:edge-to-Ri}, we have \(L_j = \{b,a\}\), a contradiction.
\end{proof}

\smallskip
\noindent
\textbf{Part 2.} 
In what follows, we show how to color the edges in \(E^*(\calS)\).
In particular, we build \(F_1,\ldots, F_k\) from \(R_1,\ldots, R_k\).
Start with \(F_i = H[V_i] \cup R_i\) for every \(i\in [k]\).
The proof is divided into two steps, namely, Step 1 and Step 2, which are performed in order.
In Step 1, we show how to deal with the edges in \(E^*(i,j)\) for \(i,j \in [k]\) with \(i\neq j\);
and in Step 2, we show how to deal with the edges in \(E^*(i,i)\) for \(i \in [k]\).
In Step 1, we add each edge of \(E^*(i,j)\) to either \(F_i\) or \(F_j\).
This is done so that \(F_i\cup x_iy_i\) and \(F_j\cup x_jy_j\) remain connected and acyclic 
throughout the process.
In Step 2, we find a suitable \(j\in [k]\setminus\{i\}\), 
and add the (unique) edge in \(E^*(i,i)\) to \(F_j\).
For that we eventually need to recolor one edge.

Fix \(i\in [k]\). 
Some vertices of \(H\) are added to \(F_i\) throughout the process as follows.
When we color the edges in \(E^*(i,j)\) for \(j\in [k]\setminus\{i\}\),
we add a vertex \(b\in L_j\) to \(F_i\) if and only if some edge \(ab\in E^*(i,j)\)
is colored with color \(i\).
Observe that to color such \(ab\) with color \(i\), we must guarantee that \(b\) 
is not already in \(V(F_i)\), otherwise \(F_i + x_iy_i + ab\) would have a cycle.
Moreover, when coloring the edges in \(E^*(i,j)\), we color at most one edge incident to \(b\in L_j\) with color \(i\)
to avoid creating cycles.
In particular, when \(b\) is added to \(F_i\), \(b\) becomes a leaf of \(F_i\).
Finally, we color the edges in \(E^*(i,i)\),
i.e., uncolored edges joining the two representatives of \(V_i\).
If there is such an edge, it will be colored with a color \(j\)
for which \(L_i \cap V_j = \{a\}\),
and in this case, the vertex \(a'\in L_i\setminus\{a\}\) is added to \(F_j\),
and becomes a leaf of \(F_j\).
When we recolor some edge (in Step 2), say in \(E^*(i,j)\), 
we assume that the corresponding vertices
are added or removed so that \(F_i + x_iy_i\) and \(F_j + x_jy_j\) remain connected.
In what follows, the vertices in \(V_i\cup V(R_i)\) are called the \emph{internal} vertices of \(F_i\),
while the vertices in \(V(F_i) \setminus (V_i\cup V(R_i))\) are called the \emph{external} vertices of \(F_i\).

Throughout the process, we keep the following invariant.
Let \(i,j\in [k]\) with \(i\neq j\), and let \(L_j = \{b,b'\}\). 
In Step 1, 
before coloring \(E^*(i,j)\), if \(b\in V(F_i)\), then \(b\) is an internal vertex of \(F_i\);
and after coloring \(E^*(i,j)\), if \(b\in V(F_i)\), then either \(b\) is an internal vertex of \(F_i\),
or some edge incident to \(b\) in \(E^*(i,j)\) is colored with color \(i\).
In other words, if \(b\in L_j\) is an external vertex of \(F_i\),
then there is some edge in \(E^*(i,j)\) colored with color~\(i\).
Therefore, before coloring \(E^*(i,j)\), a vertex of \(L_i\) belongs to \(V(F_j)\)
only if it is an internal vertex of \(F_j\),
and a vertex of \(L_j\) belongs to \(V(F_i)\) only if it is an internal vertex of \(F_i\).
In Step 2, 
before coloring an edge \(aa'\in E^*(i,i)\),
we have \(a\in V(F_j)\) if and only if either \(a\) is an internal vertex of \(F_j\),
or some edge incident to \(a\) in \(E^*(i,j)\) is colored with color \(j\);
and after coloring an edge \(aa'\in E^*(i,i)\),
we have \(a\in V(F_j)\) if and only if either \(a\) is an internal vertex of \(F_j\),
or some edge incident to \(a\) in \(E^*(i,j)\) is colored with color \(j\),
or if \(a'\in V_j\) and \(aa'\) is colored with color \(j\).
In particular, throughout the proof an external vertex of \(F_i\) is a leaf of \(F_i\),
and its unique edge in \(F_i\) joins it to a vertex in \(V_i\cup L_i\).

Before entering Step 1,
recall that, by Claim~\ref{claim:struct_self_representative}, the subgraph \(W\) of \(G[E^*(\calS)]\) induced by the set of self-representatives is acyclic.
Thus we can orient the edges of \(W\) so that each self-representative has at most one outgoing edge joining it to another self-representative.
So now we may have some directed edges in \(E^*(\calS)\).

\smallskip
\noindent
\textbf{Step 1. Coloring the edges in \(E^*(i,j)\) with \(i\neq j\).}
We say that an edge \(ab\in E^*(i,j)\) with \(a\in L_i\) and \(b\in L_j\) is \emph{free}
if \(a\notin V(F_j)\) and \(b\notin V(F_i)\).
In what follows let \(L_i = \{a,a'\}\) and \(L_j = \{b,b'\}\).
The proof is divided into two cases,
depending on whether there is a non-free edge.

\smallskip
\noindent
\textbf{Case 1. Every edge of \(E^*(i,j)\) is free.}
In this case, 
adding an edge \(xy\) with \(x\in L_i\) and \(y\in L_j\) to either \(F_i\) or \(F_j\) 
does not create a cycle because, since \(xy\) is free, we have \(y\notin V(F_i)\) and \(x\notin V(F_j)\).
Recall that, as observed above, we add at most one edge incident to \(y\) to \(F_i\),
and at most one edge incident to \(x\) to \(F_j\).
If \(a,a',b,b'\) are all formal representatives,
then we take \(M_i\) and \(M_j\) as any two matchings that partition \(E^*(i,j)\)
-- this can be done because \(E^*(i,j)\) spans a subgraph of \(K_{2,2}\), and hence has chromatic index at most \(2\) --
and add \(M_i\) to \(F_i\) and \(M_j\) to \(F_j\).

Thus, we may assume that there is a self-representative in \(L_i\cup L_j\), say \(a\).
Suppose that \(E^*(i,j)\cap E(W) = \emptyset\), 
i.e., no edge leaving a self-representative (a directed edge) is in \(E^*(i,j)\).
Then every edge of \(E^*(i,j)\) is incident to a formal representative.
By Claim~\ref{claim:self-representative-degree}, we have \(d^*_{L_j}(a) \leq 1\),
and by Claim~\ref{claim:degree-to-self-representative}, we have \(d^*_{L_i}(b) \leq 1\) and \(d^*_{L_i}(b') \leq 1\).
Suppose \(d^*_{L_j}(a) = 1\). 
Without loss of generality, suppose \(ab\in E^*(i,j)\).
Then \(E^*(i,j) \subseteq \{ab,a'b'\}\), and we can add \(ab\) to \(F_j\).
If \(a'b'\in E^*(i,j)\), we add \(a'b'\) to \(F_i\) if \(a'\) is a formal representative.
If \(a'\) is a self-representative, then, in this case, \(b'\) must be a formal representative, and then we can add \(a'b'\) to \(F_j\).
Thus, we may assume \(d^*_{L_j}(a) = 0\).
In this case we have \(E^*(i,j) \subseteq \{a'b,a'b'\}\).
If \(d^*_{L_j}(a') = 0\), there is nothing to do.
If \(d^*_{L_j}(a') = 1\),  say, \(a'b\in E^*(i,j)\),
then as above we add \(a'b\) to \(F_i\) if \(a'\) is a formal representative,
and we add \(a'b\) to \(F_j\), otherwise.
If \(d^*_{L_j}(a') = 2\), by Claim~\ref{claim:self-representative-degree},
\(a'\) must be a formal representative,
and then we add both \(a'b\) and \(a'b'\) to \(F_i\).
Observe that no self-representative had one of its edges colored with its color.

Now, suppose, without loss of generality, 
that \(V_i\) has a self-representative \(a\) whose (directed) outgoing edge goes to \(b\).
By Claim~\ref{claim:self-representative-degree} we have \(d^*_{L_j}(a) = 1\) and \(d^*_{L_i}(b) = 1\).
Therefore, \(E^*(i,j) \subseteq \{ab,a'b'\}\).
We add \(ab\) to \(F_i\).
If \(a'b'\notin E^*(i,j)\), then we are done.
Thus, suppose \(a'b'\in E^*(i,j)\).
If \(a'\) is a formal representative, we add \(a'b'\) to \(F_i\), and
if \(a'\) is a self-representative, but \(b'\) is a formal representative, we add \(a'b'\) to \(F_j\).
If both \(a'\) and \(b'\) are self-representatives,
then \(a'b' \in E(W)\),
and hence \(a'b'\) leaves either \(a'\) or \(b'\).
If \(a'b'\) leaves \(a'\), then we add \(a'b'\) to \(F_i\),
and if \(a'b'\) leaves \(b'\), then we add \(a'b'\) to~\(F_j\).

\smallskip
\noindent
\textbf{Case 2. There is a non-free edge in \(E^*(i,j)\).}
We can assume, without loss of generality, that \(ab\in E^*(i,j)\) and \(b\in V(F_i)\).
By the invariant, \(b\) is an internal vertex of \(F_i\), i.e., \(b\in V_i\cup V(R_i)\).
By Claim~\ref{claim:no-edge-on-self-representative} applied in \(i\), 
\(a\) is a formal representative.
If \(b\in V(R_i)\setminus V_i\),
then, by Claim~\ref{claim:edge-to-Ri} we have \(L_i = \{a,b\}\),
a contradiction.
Thus, we may assume that \(b\in V_i\).
By Claim~\ref{claim:edge-formal-to-root-new}, 
\(a'\) and \(b\) are formal representatives,
\(R_i = va'a\) for some \(v\in V_i\setminus \{b\}\),
and \(a\notin V_j\cup V(R_j)\).
By the invariant, we conclude that \(a\notin V(F_j)\).
Then we can color \(ab\) with color \(j\).
Note that since \(G\) is triangle-free and \(a'a, ab\in E(G)\), we have \(a'b\notin E(G)\),
and hence \(d_{L_i}(b) = 1\).
Note that, since \(G\) is triangle-free and \(a'a\in E(G)\), then \(d_{L_i}(b') \leq 1\).
Suppose that \(d^*_{L_i}(b') = 1\).
Then \(b' \neq v\),
otherwise since \(va'\in E(R_i)\) we have \(d_{L_i}(b') - d^*_{L_i}(b') \geq 1\),
and hence \(d_{L_i}(b') = d^*_{L_i}(b') + (d_{L_i}(b') - d^*_{L_i}(b'))\geq 2\),
a contradiction.
Therefore \(b'\notin V_i\cup V(R_i)\),
and we can color the unique edge in \(E^*(i,j)\) incident to $b'$ with color \(i\).

\smallskip
\noindent
\textbf{Step 2. Coloring the edges in \(E^*(i,i)\) for \(i\in [k]\).}
 It remains to color the edges \(aa'\in E^*(\calS)\) with \(L_i = \{a,a'\}\) for some \(i\).
 By Claim~\ref{claim:no-edge-on-self-representative}, \(a\) and \(a'\) are formal representatives.
 By Claim~\ref{claim:structure-of-uncolored-edge-joining-representatives},
 \(R_i\) consists of two components, each of which is a trapped edge,
 say \(E(R_i) = \{ua,u'a'\}\) with \(V_i = \{u,u'\}\).
 Let \(j\in [k]\) be such that \(a\in V_j\).
 Since \(ua\) is a trapped edge and \(a\in L_i\), we have \(u\in L_j\).
 By Claim~\ref{claim:strong-structure-of-uncolored-edge-joining-representatives},
 we have \(a'\notin V_j\cup V(R_j)\),
 i.e., \(a'\) is not an internal vertex of \(F_j\).
 If \(a'\notin V(F_j)\), then we can color \(aa'\) with color \(j\), and we are done.
 Observe that this keeps the invariant.
 Therefore, we may assume that \(a'\in V(F_j)\).
 By the invariant, since \(a'\) is not an internal vertex of \(F_j\),
 some edge \(ba'\in E^*(\calS)\) incident to \(a'\) 
 is colored with color \(j\), and either 
 (i) \(ba'\in E^*(i,j)\) with \(b\in L_j\), or
 (ii) \(b\in V_j\) and \(L_i = \{b,a'\}\).
 Since \(ba'\) is colored, while \(aa'\) is not colored,
 we have \(b \neq a\), and hence \(L_i \neq \{b,a'\}\).
 Therefore, (ii) does not hold.
 So we must assume (i). In particular, we have \(b\in L_j\).
 In what follows, we prove that \(b\notin V(F_i)\).
 First, suppose that \(b\) is an internal vertex of \(F_i\).
 If \(b = u\), then \(uaa'u\) induces a triangle in \(G\), a contradiction.
 Thus, we may assume \(b \in L_j\setminus \{u\}\).
 Note that \(b\neq u'\), because \(u'a'\in E(R_i)\).
 In particular, \(b\notin V_i\).
 Moreover, \(b\notin L_i\) because \(L_i\cap L_j = \emptyset\).
 Therefore, since \(E(R_i) = \{ua,u'a'\}\), we have \(V_i\cup V(R_i) =  V_i \cup L_i\),
 and hence \(b\) is not an internal vertex of \(F_i\).
 Now, if \(b\in V(F_i)\), but \(b\) is an external vertex of \(F_i\),
 then, by the invariant,
 some edge \(a^*b \in E^*(\calS)\) incident to \(b\) is colored with color \(i\), and either
 (i') \(a^*b\in E^*(i,j)\) and \(a^*\in L_i\), or 
 (ii') \(a^*\in V_i\) and \(L_j = \{a^*,b\}\).
 In case (i'), since \(ba'\in E(F_j)\), we must have \(a^*\neq a'\), and hence \(a^* = a\),
 but then \(baa'\) induces a triangle in \(G\), a contradiction.
 So, we must assume (ii').
 Since \(a^*b\in E^*(\calS)\) and \(L_j = \{a^*,b\}\), 
 by Claim~\ref{claim:structure-of-uncolored-edge-joining-representatives},
 \(R_j\) consists of two components, each consisting of a trapped edge.
 Since \(ua\in E(R_i)\), we must have \(ab\in E(R_j)\),
 but then \(ubau\) induces a triangle in \(G\), a contradiction.
 Therefore, \(b\notin V(F_i)\) as desired. 
 Then we recolor \(ba'\) with color \(i\) and color \(aa'\) with color \(j\) (see Figure~\ref{fig:step2}).
 Observe that this keeps the invariant above: 
 \(b\) is added to \(F_i\) by adding \(ba'\in E^*(i,j)\) to \(F_i\), 
 and \(a'\) is added to \(F_j\) by adding \(aa'\) to \(F_j\), where we have \(a\in V_j\).
 Moreover, observe that since \(a'\) is a formal representative of \(V_i\),
 (re)coloring \(ba'\) with color \(i\) does not increase the degree in \(F_i\) of the vertices in \(V_i\).
 This concludes Step 2.

\begin{figure}[H]
    \centering
    \begin{subfigure}[b]{0.48\textwidth}
        \centering
	\begin{tikzpicture}[
	    scale=0.75,
	    every node/.style={font=\small},
	    colorI/.style={draw={rgb,255:red,213;green,94;blue,0}, line cap=round, dash pattern=on 0pt off 3.5pt},
	    colorJ/.style={draw={rgb,255:red,0;green,114;blue,178}, dash pattern=on 6pt off 3pt},
	    edgeI/.style={colorI, line width=2.2pt},
	    edgeJ/.style={colorJ, line width=1.6pt},
	    edgeStar/.style={black, line width=1.2pt},
	    wavy/.style={decorate, decoration={snake, amplitude=1.1mm, segment length=9mm, pre length=2mm, post length=2mm}},
	    pathI/.style={edgeI, wavy},
	    pathJ/.style={edgeJ, wavy},
	    pathStar/.style={edgeStar, wavy},
	    setI/.style={colorI, line width=1.8pt},
	    setJ/.style={colorJ, line width=1.4pt},
	    labelI/.style={text={rgb,255:red,213;green,94;blue,0}},
	    labelJ/.style={text={rgb,255:red,0;green,114;blue,178}},
	    selfrep/.style={rectangle, fill=black, inner sep=0pt, minimum size=6.5pt}, 
	    formalrep/.style={diamond, fill=black, inner sep=0pt, minimum size=9pt},     
	    unknown/.style={circle, fill=black, inner sep=0pt, minimum size=6pt},       
	]
	    \draw[setI] (5,0) ellipse (1.0cm and 1.7cm);
	    \node[labelI] at (5,-2.05) {$L_i$};
	    \draw[setJ] (5,1.7) ellipse (0.85cm and 1.35cm);
	    \node[labelJ] at (5.8,3.0) {$V_j$};
	    \draw[setI] (0,0) ellipse (1.0cm and 1.7cm);
	    \node[labelI] at (0,-2.05) {$V_i$};
	    \draw[setJ] (0,1.7) ellipse (0.85cm and 1.35cm);
	    \node[labelJ] at (-0.8,3.1) {$L_j$};

	    \node[formalrep, label=above:{$a$}]        (a)  at (5, 0.6)    {};
	    \node[formalrep, label=below:{$a'$}]        (a2) at (5,-0.6)    {};
	    \node[formalrep, label=below:{$u$}]        (u)  at (0, 0.6)    {};
	    \node[unknown,   label=below:{$u'$}]       (u2) at (0,-0.6)    {};
	    \node[unknown,   label=below:{$b$}]        (b)  at (0, 2.65)    {};

	    \draw[edgeI] (a) -- (u);
	    \draw[edgeI] (a2) -- (u2);

	    \draw[edgeStar] (a) -- (a2);
	    \draw[edgeJ] (a2) -- (b);
	\end{tikzpicture}
        \caption{}
        \label{fig:step2-recolor-before}
    \end{subfigure}
    \hfill
    \begin{subfigure}[b]{0.48\textwidth}
        \centering
	\begin{tikzpicture}[
	    scale=0.75,
	    every node/.style={font=\small},
	    colorI/.style={draw={rgb,255:red,213;green,94;blue,0}, line cap=round, dash pattern=on 0pt off 3.5pt},
	    colorJ/.style={draw={rgb,255:red,0;green,114;blue,178}, dash pattern=on 6pt off 3pt},
	    edgeI/.style={colorI, line width=2.2pt},
	    edgeJ/.style={colorJ, line width=1.6pt},
	    edgeStar/.style={black, line width=1.2pt},
	    wavy/.style={decorate, decoration={snake, amplitude=1.1mm, segment length=9mm, pre length=2mm, post length=2mm}},
	    pathI/.style={edgeI, wavy},
	    pathJ/.style={edgeJ, wavy},
	    pathStar/.style={edgeStar, wavy},
	    setI/.style={colorI, line width=1.8pt},
	    setJ/.style={colorJ, line width=1.4pt},
	    labelI/.style={text={rgb,255:red,213;green,94;blue,0}},
	    labelJ/.style={text={rgb,255:red,0;green,114;blue,178}},
	    selfrep/.style={rectangle, fill=black, inner sep=0pt, minimum size=6.5pt}, 
	    formalrep/.style={diamond, fill=black, inner sep=0pt, minimum size=9pt},     
	    unknown/.style={circle, fill=black, inner sep=0pt, minimum size=6pt},       
	]
	    \draw[setI] (5,0) ellipse (1.0cm and 1.7cm);
	    \node[labelI] at (5,-2.05) {$L_i$};
	    \draw[setJ] (5,1.7) ellipse (0.85cm and 1.35cm);
	    \node[labelJ] at (5.8,3.0) {$V_j$};
	    \draw[setI] (0,0) ellipse (1.0cm and 1.7cm);
	    \node[labelI] at (0,-2.05) {$V_i$};
	    \draw[setJ] (0,1.7) ellipse (0.85cm and 1.35cm);
	    \node[labelJ] at (-0.8,3.1) {$L_j$};

	    \node[formalrep, label=above:{$a$}]        (a)  at (5, 0.6)    {};
	    \node[formalrep, label=below:{$a'$}]        (a2) at (5,-0.6)    {};
	    \node[formalrep, label=below:{$u$}]        (u)  at (0, 0.6)    {};
	    \node[unknown,   label=below:{$u'$}]       (u2) at (0,-0.6)    {};
	    \node[unknown,   label=below:{$b$}]        (b)  at (0, 2.65)    {};

	    \draw[edgeI] (a) -- (u);
	    \draw[edgeI] (a2) -- (u2);

	    \draw[edgeJ] (a) -- (a2);
	    \draw[edgeI] (a2) -- (b);
	\end{tikzpicture}
        \caption{}
        \label{fig:step2-recolor-after}
    \end{subfigure}
    \caption{Coloring an edge \(aa'\in E^*(i,i)\) in Step~2.
    The edge \(ba'\), colored with color \(j\),
    is recolored with color \(i\), and \(aa'\) is colored with color \(j\).}
    \label{fig:step2}
\end{figure}
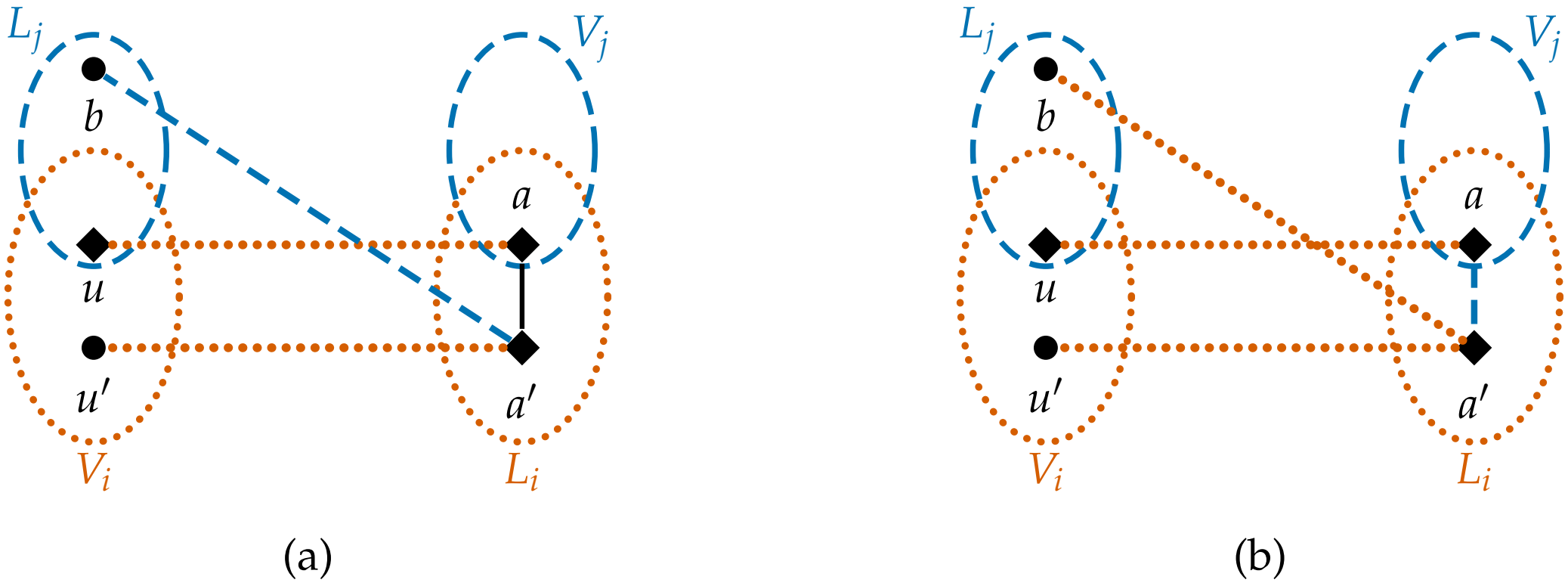

 Now, fix \(i\in [k]\).
 Note that by construction, \(F_i + x_iy_i\) is a tree. 
 This proves Lemma~\ref{lemma:dec-subgraph-k222}(ii).
 Now, let \(u\in V_i\).
 If \(u\) is a self-representative, then \(u\in V_i\cap L_i\) and
 we have \(d_{R_i}(u) \leq 1\),
 and at most one edge (its outgoing directed edge in \(W\)) was added to \(F_i\) incident to \(u\) in Case 1 of Step 1.
 If \(u\) is a formal representative, say of \(V_j\) for \(j\in [k]\) with \(j\neq i\),
 then we have \(d_{R_i}(u) \leq 2\), and in Step 1 no edge incident to \(u\) received color \(i\).
 Finally, at most one edge incident to \(u\) was added to \(F_i\) in Step 2.
 Therefore, \(d_{F_i}(u) \leq 3\).
 This proves Lemma~\ref{lemma:dec-subgraph-k222}(i),
 which concludes the proof.
\end{proof}

\section{Conclusion}\label{sec:conclusion}

In this paper, we explore a weakening of Gallai's Path Decomposition Conjecture.
We do not rule out the possibility that a simpler strategy
may yield a stronger result.
For example, one may pick the Lovász cycle--path decomposition yielded by Theorem~\ref{thm:lovasz},
and distribute edges between the elements 
so that each cycle is ``broken'' and no new cycle is created.
This must be done so that each vertex gets at most \(o(\sqrt{n})\) edges,
and at most one new element is created (in the case \(n\) is odd).
Nevertheless, there are clear directions for improving our main result (Theorem~\ref{thm:main}),
that may motivate developing new tools for dealing with Conjecture~\ref{conj:gallai}.

\smallskip
\noindent
\textbf{Improving the upper bound on the maximum degree.}
In this paper, we made no effort to improve the multiplicative constant, \(\sqrt{18}\).
We observe that, on the choice of \(q\) in the proof of Theorem~\ref{thm:main},
instead of choosing a power of \(2\), 
one may use stronger results for picking \(q\) as a more suitable prime power.
For example, by using the number theoretic fact\footnote{In 1972, Huxley proved that 
if \(n\) is sufficiently large, then \(p_{n+1} - p_n < p_n^\delta\)
whenever \(\delta > 7/12\),
where \(p_i\) denotes the \(i\)-th prime number.} 
due to Huxley~\cite{Huxley72} (see also~\cite{baker2001difference}),
that the smallest prime greater then or equal to \(n\), denoted by \({\rm{q}}(n)\), satisfies \({\rm{q}}(n) \leq n + o(n)\),
one may pick \(q\) as \({\rm{q}}(\sqrt{n/2})\),
obtaining a value which is asymptotically closer to \(\sqrt{n/2}\).
Such modification decreases the multiplicative constant on the maximum degree of the elements of the obtained decomposition to \(3/\sqrt{2}\),
i.e., one may prove that every triangle-free graph with \(n\) vertices that contains a perfect matching
can be decomposed into \(n/2\) trees with maximum degree at most \(3\sqrt{n/2} + o(\sqrt{n})\).
Since this modification does not yield a better asymptotic upper bound on the degrees,
it was not implemented here in order to make this presentation more self-contained.

In order to improve asymptotically the upper bound on the maximum degree of the elements of the decomposition,
one might consider using an alternative to Theorem~\ref{thm:clique-decomposition}.
In this case, we observe that any result of the type ``\(K_n\) admits a \(K_q\)-decomposition''
carries the following obstruction/limitation:
since each vertex of \(K_n\) has degree \(n-1\), and each vertex of \(K_q\) has degree \(q-1\),
the number of copies of \(K_q\) that contain each vertex of \(K_n\) is \(\lceil(n-1)/(q-1)\rceil = \Theta(n/q)\).
Therefore, using such a result in our proof 
yields a decomposition into trees in which the roots have degree \(\Omega(n/q)\) 
while the internal vertices of the trees have degree \(\Omega(q)\).
Note that the larger between these bounds is minimized when \(q = \Theta(\sqrt{n}\)).
To overcome this obstruction, one may have to redistribute degrees at least once more,
proving, for example, a version of Lemma~\ref{lemma:dec-subgraph-k222}
that yields trees with some bound on the maximum degree not only at their roots,
but also at their internal vertices.

\smallskip
\noindent
\textbf{Extending the class of graphs.}
A clear direction for extending our main theorem is proving that 
every connected graph can be decomposed into at most \(\lceil n/2\rceil\)
trees with maximum degree \(o(n)\).
Two natural intermediate directions that will guide our next efforts
are obtained by removing conditions on Theorem~\ref{thm:main},
namely, proving such a result for
triangle-free graphs, or for graphs with a perfect matching.

\section*{AI Disclosure Statement}

This is an AI-free research: no AI was used for developing ideas or solutions to any step of the proof nor for its exposition.

AI tools have been used for elaborating figures and on reviewing the writing and clarity of the paper.
The fourth author thanks OpenAI for providing access to publicly available models of ChatGPT through the \emph{ChatGPT for Academic Researchers} program.


\end{document}